\documentclass[a4paper]{article}
\usepackage[utf8]{inputenc}
\usepackage[backend=biber,style=vancouver,sorting=none, citestyle=numeric-comp, natbib=true,doi=false,url=false,isbn=false]{biblatex}
\AtEveryBibitem{%
  \clearfield{langid}%
  \clearfield{langidopts}%
  \clearlist{language}%
}
\AtEveryBibitem{%
  \clearfield{month}%
  \clearfield{day}%
}

\DeclareFieldFormat{labelnumberwidth}{\mkbibbrackets{#1}}
\usepackage{makecell}
\usepackage[T1]{fontenc}
\usepackage{graphicx}
\usepackage[style=base,figurename=Fig.,labelfont=bf,labelsep=period]{caption}
\usepackage{amsmath}
\usepackage{newtxtext,newtxmath}
\usepackage[colorlinks=true,citecolor=blue,linkcolor=black]{hyperref}
\usepackage{pdflscape} 
\usepackage{longtable}
\usepackage{array}
\usepackage{tabularx}
\usepackage{multirow}
\usepackage{multicol}
\definecolor{SkyBlue}{RGB}{86,180,233}
\definecolor{BluishGreen}{RGB}{0,158,115}
\definecolor{Vermillion}{RGB}{213,94,0}
\definecolor{Beige}{RGB}{230,214,179}     
\definecolor{Pink}{RGB}{255,153,153}      
\definecolor{Blue}{RGB}{153,153,255}      
\usepackage{soul}      
\usepackage{xcolor}    
\sethlcolor{yellow}    
\usepackage{float}
\usepackage{placeins}
\usepackage{rotating}  
\usepackage[normalem]{ulem}
\usepackage{pgfplots}
\pgfplotsset{compat=1.18}
\usepackage{xcolor}
\definecolor{oiBlue}{HTML}{56B4E9}   
\definecolor{oiOrange}{HTML}{E69F00} 
\definecolor{oiRed}{HTML}{D55E00}    
\pgfplotscreateplotcyclelist{categoryColors}{
{fill=blue!70,   draw=black},
{fill=orange!80, draw=black},
{fill=green!65!black, draw=black},
{fill=red!70,    draw=black},
{fill=purple!65, draw=black},
{fill=cyan!70,   draw=black},
{fill=magenta!60,draw=black},
{fill=brown!65,  draw=black},
{fill=teal!70,   draw=black},
{fill=lime!70!black, draw=black},
{fill=yellow!80!black, draw=black},
{fill=gray!70,   draw=black},
{fill=violet!55, draw=black},
}

\usepackage{pdflscape}
\usepackage{ragged2e}
\usepackage{booktabs}
\usepackage{listings} 
\usepackage{tikz}
\usepackage{pgf-pie}
\usetikzlibrary{patterns,calc,patterns.meta,positioning}
\usepackage{sansmath}   
\usepackage{siunitx}    
\newcolumntype{Y}{>{\RaggedRight\let\newline\\}X}

\usepackage{authblk}

\usepackage{fullpage}
\pgfplotsset{compat=1.18}

\definecolor{mildblue}{RGB}{184,205,225}
\definecolor{moderateblue}{RGB}{105,170,207}
\definecolor{deepblue}{RGB}{20,91,160}
\usepackage{tikz}
\usetikzlibrary{arrows.meta}

\usepackage{tikz,array,tabularx,amsmath}
\usetikzlibrary{positioning,arrows.meta}

\tikzset{
  dec/.style={draw,rounded corners=1pt,fill=blue!10,minimum height=5mm,inner sep=2.5pt,font=\footnotesize},
  unc/.style={circle,draw,fill=orange!25,inner sep=0.5pt,minimum size=5mm,font=\footnotesize},
  flow/.style={-{Stealth[length=1.4mm]},thick}
}

\begin{document}

\normalsize

\title{Optimization-Based Approaches to Disruptions and Deep Uncertainty in Energy Systems: A Systematic Literature Review}

\author[1]{Ghazaleh Saboori\thanks{Corresponding author: ghazaleh.g.saboori@jyu.fi}}
\author[1]{Giovanni Misitano}
\author[1]{Soumen Atta}
\author[2]{Erin Baker}
\author[1]{Babooshka Shavazipour}

\affil[1]{University of Jyvaskyla, Faculty of Information Technology, P.O. Box 35 (Agora), FI-40014 University of Jyvaskyla, Finland} 
\affil[2]{Department of Mechanical and Industrial Engineering, University of Massachusetts, Amherst, MA 01003, United States}

\maketitle

\begin{abstract}
Energy systems face disruptions, from extreme weather and technological failures to cyberattacks and geopolitical shocks, whose consequences and timing are often unpredictable in advance, potentially pushing decision-making into deep uncertainty.
Despite growing interest in robustness, resilience, and antifragility as coping strategies, the optimization literature on energy systems lacks two things: a structured connection between disruption sources and the uncertainty levels they generate, and a concrete, implementable guidance on which strategy is most appropriate given a problem's characteristics and decision-maker preferences.

We address these gaps through a systematic review study.
Our contributions are threefold. First, we map disruption sources to uncertainty levels, identifying which disruption types generate which uncertainty level and why. Second, we conduct a terminological inspection of the reviewed literature, examining whether studies claiming these concepts apply them according to operational definitions of each concept.
Third, building on this mapping and the inspection, we derive a flowchart for selecting coping strategies, operationalizing the choice between robustness, resilience, and antifragility as a function of uncertainty level, system characteristics, and decision-maker preferences. We find that antifragility is frequently claimed but rarely operationalized in the reviewed studies: only one study demonstrates measurable benefit from disorder. In the reviewed optimization-based literature, robustness-oriented formulations are most common, whereas resilient and antifragile approaches within multi-objective, deep uncertainty frameworks remain early-stage, defining a clear direction for future research. 

\begin{flushleft}
\end{flushleft}
\end{abstract}

\normalsize

\section{Introduction}
\setlength{\parindent}{20pt}
Energy systems are fundamental to modern societies, powering industry, transportation, and daily life. Under known conditions, energy supply and demand are balanced, and the infrastructure operates as planned, ensuring continuous access to electricity, gas, and other energy resources. However, the energy landscape is increasingly complex and vulnerable to disruptions \citep{li_research_2017}. 
Some disruptions are inherently difficult to predict because decision-makers cannot predict when, where, or why they will occur. In some cases, decision-makers may not even regard such disruptions as plausible until they happen. In others, they may be excluded from consideration because of insufficient evidence or because their low probability of occurrence (outliers) makes them difficult to incorporate into planning. Such highly unexpected disruptions can be characterized as \textbf{Black Swan} events \citep{taleb_black_2007}. More broadly, unpredictability is a fundamental characteristic of uncertainty, which arises from variability and randomness caused by natural events (e.g., extreme weather, geological hazards, or technological failures) as well as human-induced factors (e.g., cyberattacks, political conflicts, energy transitions, or supply chain disruptions) \citep{lawrence_cascading_2020}.
Further complicating matters, even when an extreme event occurs, its consequences for energy systems can be unpredictable and often harmful.

Uncertainty can be understood as the gap between what is known and the unattainable ideal of complete deterministic knowledge of the relevant system \citep{walker_defining_2003}. This gap may concern future events, system parameters, or human behavior~\citep{shavazipour_multi-objective_2021}. 
Disruptions often deepen this gap by introducing or reinforcing uncertainty and reducing the reliability or completeness of information. As a result, decision-making becomes harder, especially when the timing, location, and operational consequences of potential disruptions are unknown.
Uncertainty can be studied from different dimensions and degrees~\citep{walker_defining_2003}, ranging from \textbf{mild uncertainty} (where complete statistical data is available, and all stakeholders agree on the model, the probabilities of future states of the world, and outcomes) to \textbf{deep uncertainty}, where such agreement is lacking~\citep{walker_adapt_2013,shavazipour_multi-objective_2021}. 
Indeed, mild uncertainty matches what \citet{knight1964risk} called ``risk'' as the calculable and controllable part of the unknown, and many probabilistic methods have been developed to handle this kind of uncertainty~\citep{quade1975analysis, morgan1990uncertainty}. The intractable and uncontrollable component, what \citet{knight1964risk} called ``uncertainty'', corresponds to deep uncertainty, often associated with less-known future states of the world or scenarios~\citep{shavazipour_multi-objective_2021}.

In deep uncertainty, because of high complexity, the focus is on identifying decision strategies that work across various future scenarios, known as \textbf{robust} decisions. In contrast, regular probabilistic methods concentrate on finding an optimal decision with respect to the expected value, which may fail in specific scenarios~\citep{lempert_shaping_2003, Lempert2006, marchau_decision_2019, shavazipour_multi-scenario_2021, shavazipour_let_2025}. 
Note that, unlike this, robustness does not necessarily mean being optimal on average or with respect to any other aggregation of scenarios (see, e.g., \citep{shavazipour_sustainable_2020, shavazipour2026ms2mop}); instead, the main focus of robust decision making is to identify scenarios in which a decision may fail, present those situations to decision-makers, and seek decisions with acceptable performance across many scenarios. For example, if 100\% robustness is required, a decision must perform satisfactorily in all scenarios. 
While robust decisions seek to avoid failure, \textbf{resilience} relaxes this restriction by tolerating short periods of low performance and focusing on recovery to the previous performance level \citep{taleb_antifragility_2013, park_integrating_2013}.
Because robust and resilient strategies aim to cope with deep uncertainty and disruptions rather than avoid them, they reflect a survival-oriented mindset. In contrast, the more recent concept of \textbf{antifragility} treats disruptions as opportunities for system improvement \citep{taleb_things_2012, taleb_mathematical_2013}. Antifragile systems not only withstand shocks but also adapt to and benefit from them. However, the complexity of such diverse thinking and the impossibility of developing antifragile strategies for all cases have limited the exploration, particularly in the energy sector.

In general, robustness, resilience, and antifragility, hereinafter called \textbf{coping strategies}, respond differently to environmental changes. The suitability of each strategy depends on the problem's characteristics, the nature and degree of uncertainty, and decision-makers' preferences. However, the current literature offers limited guidance on selecting an appropriate coping strategy under different conditions and levels of uncertainty.
This limitation matters especially in real-world problems with long-term consequences, where uncertainty may be deep and future conditions cannot be reliably characterized. Addressing such uncertainty therefore requires not only robust strategy design but also the capacity to adapt as new information becomes available. \textbf{Decision-making under deep uncertainty (DMDU)} provides a suitable framework by supporting exploratory, adaptive, and learning-oriented approaches in situations where outcomes are poorly known \citep{walker_adapt_2013, baker_robust_2025}. However, the existing DMDU literature has focused primarily on vulnerabilities and robust strategies, with far less attention to resilience and, in particular, antifragility. Although the possibility of identifying opportunities (scenarios with very good performance) is mentioned in early DMDU texts, to the best of our knowledge, its usage and potential relation to antifragility have never been discussed. 

Given this complex context, the central Research Questions (RQs) of the conducted literature review are as follows: 

\begin{enumerate}
    \item[RQ1:]\label{RQ1} What kinds of disruption are considered in recent optimization-based studies in energy systems, and how are they classified?
    
    \item[RQ2:]\label{RQ2} How has the optimization-based academic literature addressed disruptions in energy systems?
    
    \item[RQ3:]\label{RQ3} Under which problem conditions has each coping strategy been applied in optimization-based decision support for energy systems under disruptions and deep uncertainty, and how have studies verified that their solutions are robust, resilient, or antifragile?

    \item[RQ4:]\label{RQ4} How could future research avenues in optimization-based decision support for energy systems under disruptions be shaped?

\end{enumerate}

Despite a growing body of optimization-based reviews on energy systems under disruption (e.g., \citep{maryam_review_2017, Bellos2018738, ramezani_approaches_2020, faruquee_typology_2024, dacre_advancing_2024, luo_shared_2024}), the literature still lacks a review that addresses our RQs. In particular, no prior review offers an integrated treatment of: 1) the connection between disruption sources and levels of uncertainty, and 2) suitable coping strategies under different problem characteristics and stakeholders' preferences. 
\citet{ramezani_approaches_2020} present a relevant review to our study, exploring concepts and approaches for managing disruptions in collaborative business ecosystems with a focus on resilience and antifragility. While this study addresses parts of our RQs, such as disruption classifications and recent coping strategies, its broad, interdisciplinary scope and lack of categorization of uncertainty levels limit its comprehensiveness. Other recent reviews on energy systems and disruptions address deep uncertainty only indirectly, as many emphasize resilience conceptually \citep{faruquee_typology_2024,dacre_advancing_2024} and rely on definitions that do not directly address our RQs \citep{luo_shared_2024}. 
Others focus narrowly on mathematical optimization or specific energy sectors \citep{maryam_review_2017}, or systemic risks related to energy security and transition, which restricts their applicability to broader energy landscapes \citep{Bellos2018738}.

To address these research gaps, this study makes the following contributions, all derived from the systematic synthesis of the reviewed literature. First, we construct a structured mapping between disruption sources and uncertainty levels, showing which disruption types generate mild, moderate, or deep uncertainty in energy systems and why. Second, we conduct a terminological inspection of the reviewed literature; that is, we systematically examine whether studies claiming to apply robustness, resilience, or antifragility actually do so according to our operational definitions (given in Section~\ref{conceptual_framework}). 
Third, drawing on the mapping and the inspection, we derive a flowchart that recommends robustness, resilience, or antifragility as the primary coping strategy based on a problem's uncertainty level, system characteristics, and decision-makers preferences, thereby translating the review findings into practical guidance for selecting a coping strategy. 
Moreover, examples and applications of each coping strategy in energy systems clarify their practical implications and highlight their advantages, disadvantages, and limitations.

The remainder of this article is organized as follows. Section \ref{conceptual_framework} provides background information, including key terminology, foundational concepts, and a brief overview of the key concepts used throughout the study. Section \ref{methodology} presents our reviewing methodology. Section \ref{review of coping strategies} then presents a literature review of disruption sources, coping strategies, and associated uncertainty-handling approaches. Section \ref{Results and Synthesis} presents descriptive statistics that synthesize the literature. In Section \ref{Discussion}, we discuss our perspectives on the results and provide guidelines. Finally, Section \ref{Conclusions and limitations} presents the study's limitations and concluding remarks, identifies research gaps, and outlines directions for future work.

\section{Conceptual background and framework}\label{conceptual_framework}
In this section, we define the terms and key concepts used throughout the review, including energy system disruptions, their sources, levels of uncertainty, coping strategies, and the decision-making concepts applied in the subsequent sections.

Uncertainty can be understood as existing along a continuum between \textbf{absolute certainty} and \textbf{total ignorance}, with several intermediate levels \citep{1971430859796085560, walker_defining_2003, Walker2013, shavazipour_multi-objective_2021}. Among various classifications of the depth of uncertainty, \citet{shavazipour_multi-objective_2021} propose three intermediate levels of uncertainty, based on the level of knowledge of (or agreement on) the plausible future scenarios and known information about the outcomes associated with those scenarios, as \textbf{mild}, \textbf{moderate}, and \textbf{deep uncertainty}. 
Uncertainty is mild when outcomes can be enumerated (in discrete problems) or fully articulated (in general), and when scenario probabilities are specified, usually manageable through expected-value or variance-based methods (regular probabilistic methods)~\citep{shavazipour_multi-objective_2021}. As uncertainty deepens, decision-makers do not know or cannot agree upon (1) appropriate models of the system, (2) plausible futures/scenarios, and (3) the possible outcomes (consequences). 
Moderate uncertainty refers to situations where outcomes can be articulated, but the probabilities of future scenarios are difficult to specify or agree on in general \citep{shavazipour_multi-objective_2021}, leading to multiple (usually not many) possible future scenarios. In contrast, in deep uncertainty, outcomes cannot be fully articulated, so probabilities are not definable, leading to vast or unbounded scenario spaces. This distinguishes deep uncertainty (characterized by disagreement and ignorance) from conventional risk, which assumes estimable probabilities \citep{Walker2013, shavazipour_visualizations_2021}.

Regular probabilistic methods manage repetitive events with strong historical information, enabling the calculation of outcome distributions and agreement on future scenarios. 
These methods, however, fall short when uncertainty is deeper, particularly when there is disagreement about the system's appropriate models, plausible futures/scenarios, and possible outcomes \citep{walker_adapt_2013}. In such cases, decision-makers can explore multiple future scenarios and evaluate their outcomes without assigning probabilities. This idea underlies the three coping strategies for deep uncertainty: robustness, resilience, and antifragility. Below, we describe each strategy and, based on the studies that first introduced it, derive an operational definition that we use to assess the reviewed studies.

Robustness mainly refers to a system’s ability to maintain stability and operational effectiveness amid disruptions \citep{park_integrating_2013}. 
The traditional definition is \textbf{min-max} (in minimization problems), or worst-case robustness, meaning withstanding the worst-case scenario or optimizing for the worst-case scenario~\citep {soyster_technical_1973, ben-tal_robust_1999, ben-tal_robust_2009}.
However, these traditional formulations often yield overly conservative and costly solutions \citep{bertsimas_price_2004, shavazipour_multi-objective_2021, shavazipour2026ms2mop}. In addition, identifying the worst-case scenario is not straightforward, and a single worst-case scenario may not exist, e.g., for economic or societal objectives, or when the case includes multiple kinds of disruptions. 
Therefore, recent studies use a less restrictive definition (e.g., \citep{lempert_shaping_2003, shavazipour_sustainable_2020}), which we adopt: \textbf{a decision is robust if it performs satisfactorily across many plausible scenarios}; worst-case robustness is the strictest case, where this must hold in all scenarios. Thus, a study applies robustness if it defines the scenarios and the satisfactory performance level and evaluates decisions across them.

To reduce the restrictions of worst-case robustness, researchers also investigate resilience, which accepts short periods of low performance while focusing on recovery to previous performance (or perhaps to a new stable equilibrium)~\citep{taleb_antifragility_2013, park_integrating_2013}. 
Redundancy and flexibility (e.g., backup capacity, alternative pathways) are vital to enhancing resilience and mitigating impacts of disruptions \citep{schmitt_quantitative_2012}. 
This coping strategy is critical for ensuring operational continuity and enabling quick recovery from failures in energy systems \citep{hasan_multi-objective_2023, lotfi_antifragile_2023-1}. \textbf{In this review, a study applies resilience only if it considers both the drop in performance during a disruption and the recovery afterward.}

However, robustness and resilience are inherently survival-oriented. 
To turn potential disaster-related threats into growth opportunities, \citet{taleb_things_2012} introduced antifragility. While a fragile system suffers from variability, an antifragile system responds in the opposite way \citep{taleb_antifragility_2013}. 
Indeed, antifragility denotes the capacity of systems to adapt, strengthen, and improve through exposure to variability; i.e., these systems not only absorb shocks but also benefit and thrive from them~\citep{taleb_antifragile_2012, ramezani_approaches_2020, shavazipour2025HYDRA}.  
They also use disruptions as catalysts for enhancement and transformation \citep{fang_emergence_2017, blecic_antifragile_2020, lotfi_antifragile_2023, coppitters_optimizing_2023}. 
Empirically, a fragile system has a concave response to variability, with limited gains and high losses; in contrast, an antifragile system has a convex response, with high gains and limited losses \citep{taleb_antifragility_2013, taleb_working_2023, coppitters_optimizing_2023}. \textbf{Accordingly, we consider a system antifragile only if its performance gain under increasing variability exceeds its performance loss; surviving or recovering alone is not enough.}

Real-world decision-making, particularly in energy systems, rarely focuses on a single objective. Because decision-makers must balance stakeholders’ priorities, they typically face multiple, conflicting objectives, such as economic performance, social impacts, and environmental outcomes. These problems are known as multiple-criteria decision-making (MCDM) problems \citep{Koksalan2011MCDM}. Because the MCDM field is extensive, it helps to classify problems by their characteristics. \citet{MacCrimmon1973MultipleObjective} divides them into multi-attribute/criteria decision analysis (MCDA) and multiobjective optimization (MOO). MCDA evaluates a typically small set of explicitly known alternatives against multiple criteria. Feasible alternatives are discrete, predetermined, and finite, such as selecting locations for power plants or waste disposal sites, or choosing among candidate cars or houses. In MOO, by contrast, the alternatives are not fully enumerated in advance. Instead, decisions are represented by decision variables subject to constraint functions, which together define a feasible region that may contain infinitely many solutions. In such settings, no single optimal solution generally exists, because improving one objective often worsens at least one other \citep{miettinen_nonlinear_1998}. Rather, the objective is to identify a set of Pareto-optimal solutions, each representing a different trade-off among the conflicting objectives.

\section{Methodology}
\label{methodology}
To align the literature review with our RQs, we follow an approach inspired by PRISMA~\citep{moher_reprintpreferred_2009} to systematically identify, screen, evaluate eligibility, and select publications. 
This review deliberately focuses on optimization-based studies, that is, studies in which coping with disruptions or uncertainty is embedded in a decision model (in the objective function, constraints, or decision mechanism) rather than assessed only descriptively. We adopt this focus because we aim to derive implementable guidance on selecting coping strategies, which requires operationalizing them within decision models. Consequently, we cover the broader literature on energy-system resilience, reliability, vulnerability, risk assessment, and DMDU only where it includes an optimization component, and readers should interpret our findings as statements about the optimization-based literature rather than the energy-systems literature as a whole. The review procedure comprises three stages (identification, screening, and eligibility assessment and inclusion), carried out in four stages and five steps.
We considered publications published through June 2026. Next, we describe each step of the review process in detail.

\textbf{Identification}\\
\textbf{Step 1:}\ First, we searched peer-reviewed journal articles in the Scopus and Web of Science (WoS) databases and limited results to English-language articles. 
To keep the search focused, we selected ``energy systems*'' as the primary field-specific keyword, since the literature on disruptions in energy systems spans multiple interconnected domains, including power networks, multi-energy resources, and energy supply chains. Using ``energy'' alone produced excessively large and unfocused results (e.g., biological energy at the cellular level), whereas ``energy systems*'' focuses the search on system-level contexts relevant to this study. To address \hyperref[RQ1]{RQ1} and \hyperref[RQ2]{RQ2}, which focus on disruption classification and approaches to addressing them, we considered the keywords ``anti*fragil*'', ``resilien*'', and ``disruption*''. 
The keyword block ``optimis*/optimiz*'' defines the query scope: it restricts the search to studies that address disruptions or uncertainty through decision models, in line with the scope stated above. Preliminary searches showed that combining it with the preceding terms still produced a very large number of results; we therefore applied the databases' keyword filters to narrow the query to energy- and uncertainty-related records. 

We chose the concept keywords ``resilien*'', ``anti*fragil*'', and ``disruption*'' to identify studies that frame their contribution in terms of disruptions or the coping strategies examined in this review. We did not include ``robust*'' as a separate term; robustness-oriented studies are therefore found only when they also refer to disruptions or resilience. 
We also did not search for related terms such as recovery, restoration, adaptation, flexibility, reliability, and vulnerability, so studies that address resilience-type questions using only these terms, without reference to resilience or disruptions, fall outside the identified set. Because our terminological inspection (Section~\ref{Results and Synthesis}) examines how studies label and implement coping strategies, restricting the search to studies that explicitly use these labels is consistent with that analysis.

In Scopus, the query was applied to titles, abstracts, and keywords (TITLE-ABS-KEY) and restricted to records indexed under the keywords ``Energy'' or ``Uncertainty'' (EXACTKEYWORD). In WoS, the concept terms were required to appear in the title (TI) or author keywords (AK) rather than in the abstract, because the WoS Topic field (TS) also searches Keywords Plus (KP) and therefore identified records matching on index terms derived automatically from the titles of the references cited in each record, rather than on the content of the study itself. Results were further restricted to records whose AK or KP fields contain ``Energy'' or ``Uncertainty'', so that the same keyword restriction applies in both databases. We included the keyword ``Uncertainty'' alongside ``Energy'' because uncertainty is central to \hyperref[RQ3]{RQ3} (which examines under which problem conditions each coping strategy has been applied in optimization-based studies under deep uncertainty) and is frequently the indexing term under which studies of disruptions are classified. The WoS search was limited to the Web of Science Core Collection (Science Citation Index Expanded, Social Sciences Citation Index, and Arts \& Humanities Citation Index) and, in both databases, to original research articles in English indexed through 30 June 2026. The search produced 456 records (Scopus: 389; WoS: 67). After removing 26 duplicates, 430 unique records remained for screening. Table~\ref{tab:Search queries} provides the databases and search queries.

\begin{table}[!h]
\centering
\caption{Search queries used to identify articles in Scopus and Web of Science (Core Collection). Both queries apply the core search to the title, abstract, and keyword fields; restrict results to records indexed under the keywords ``Energy'' or ``Uncertainty'' and to original research articles in English; and limit records to those indexed through 30 June 2026.}
\small
\begin{tabular}{|p{3cm}|p{12cm}|}
\hline
\textbf{Database} & \textbf{Query} \\
\hline
Scopus &
\texttt{TITLE-ABS-KEY ( ( "energy system*" ) AND ( anti-fragil* OR antifragil* OR resilien* OR disruption* ) AND ( optimis* OR optimiz* ) ) AND ( LIMIT-TO ( EXACTKEYWORD , "Energy" ) OR LIMIT-TO ( EXACTKEYWORD , "Uncertainty" ) ) AND ( LIMIT-TO ( DOCTYPE , "ar" ) ) AND ( LIMIT-TO ( LANGUAGE , "English" ) )}

\smallskip\\
\hline 
Web of Science (Core Collection) & \texttt{(TI=("energy system*") OR AK=("energy system*")) AND (TI=(anti-fragil* OR antifragil* OR resilien* OR disruption*) OR AK=(anti-fragil* OR antifragil* OR resilien* OR disruption*)) AND (TI=(optimis* OR optimiz*) OR AK=(optimis* OR optimiz*)) AND (AK=("Energy" OR "Uncertainty") OR KP=("Energy" OR "Uncertainty")) AND DT=(Article) AND LA=(English)}

\smallskip\\
\hline
\end{tabular}
\label{tab:Search queries}
\end{table}

\textbf{Screening}

\begin{figure}[!h]
    \centering
    \includegraphics[width=1.1\linewidth]{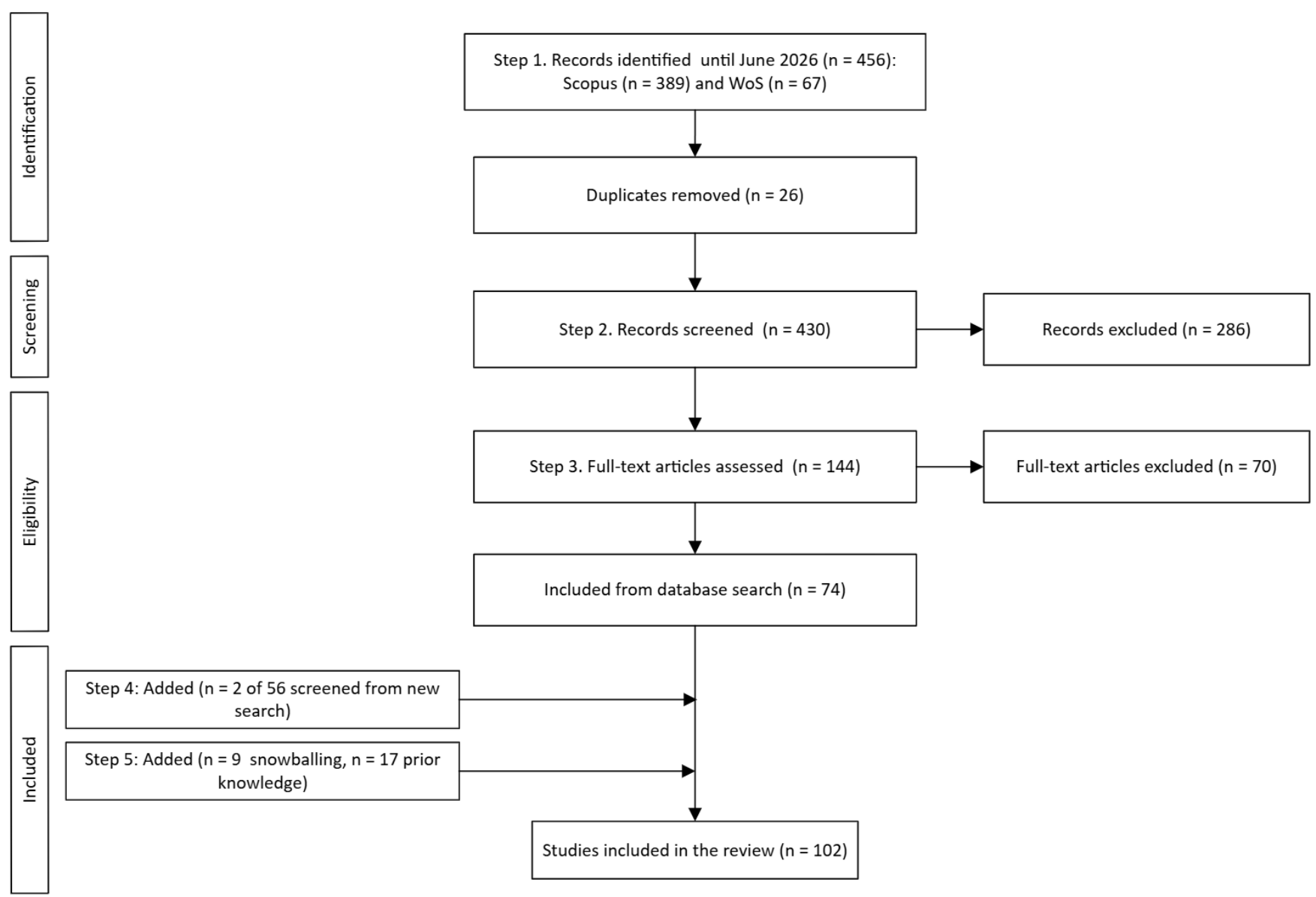}
    \caption{Flowchart of our approach, inspired by PRISMA (adapted from \citet{moher_reprintpreferred_2009}).}
    \label{fig:PRISMA flow chart}
\end{figure}

\textbf{Step 2:}\ Next, we screened the titles and abstracts of all 430 identified studies and excluded irrelevant studies according to the exclusion criteria. When the title and abstract did not provide enough information to decide, we also briefly reviewed the conclusions and other sections to ensure we did not overlook relevant articles. Records were excluded if they met any of the following criteria: (1) no uncertainty in the modeling: the study treats the system deterministically and does not represent disruptions or uncertainty in its model; (2) too narrow or too general in scope: the study focuses on a specific component or application (e.g., batteries, electric vehicles, or quantum state estimation) that does not generalize to energy-system disruptions, or addresses energy only at a level too general for system-level analysis; (3) no optimization: the study does not formulate or solve an optimization problem; (4) no coping strategy: the study models disruptions or uncertainty but proposes no strategy for coping with them (e.g., pure forecasting)
and (5) conceptual: the study is conceptual and presents no specific features, measurements, guidelines, or optimization-based methods relevant to disruptions or uncertainty. 
In total, we excluded 286 records, leaving 144 for full-text assessment. Figure~\ref{fig:PRISMA flow chart} presents the review procedure. Many studies excluded at this stage contained relevant keywords in their abstracts but lacked sufficient description or connection to the scope of this study.

\textbf{Evaluating eligibility (inclusion) and selecting publications}

\textbf{Step 3:}\ We assessed the 144 records remaining after full-text screening for eligibility. During this phase, the inclusion criteria required that a publication contain at least one of the following: (1) any definitions, properties, attributes, criteria, or features related to disruptions, including their various types and classifications; (2) any optimization-based models, strategies, or guidelines proposed for coping with disruptions or uncertainties; (3) any methods or metrics for assessing robustness, resilience, or antifragility; and (4) any guidelines for comparing different coping strategies for disruptions or uncertainties. Of these records, 70 met none of these criteria or addressed them only marginally with respect to the research questions (\hyperref[RQ1]{RQ1}--\hyperref[RQ3]{RQ3}) and were excluded, leaving 74 selected publications.

\textbf{Included studies}

\textbf{Step 4:}\ Because deep uncertainty forms a central component of \hyperref[RQ3]{RQ3} and the database search did not yield sufficient results on this topic, we conducted a complementary search in Scopus, using the query \texttt{TITLE-ABS-KEY ( ( "deep uncertainty" ) AND ( "energy" ) )}, restricted to original research articles in English indexed through 30 June 2026. This search returned 56 records, which we screened using the exclusion criteria in Step~2 and assessed against the inclusion criteria in Step~3, yielding 2 publications \citep{sharmina_envisioning_2019,haas_dealing_2023}. 

\textbf{Step 5:}\ Finally, we added 26 publications not identified by the queries in Step~1, since those queries require an energy-system term, a disruption-related term, and an optimization term to appear together in the title, abstract, or keywords. They were identified through three routes.
\textbf{Backward snowballing} from the conceptual works on coping strategies cited in Section~\ref{review of coping strategies}, conducted in April 2026 using Scopus, yielded 9 publications. These comprise foundational work on DMDU \citep{lempert_managing_2007,kalra_agreeing_2014,drouet_selection_2015}, work operationalizing antifragility in systems-of-systems and supply-chain contexts \citep{johnson_antifragility_2013,lotfi_antifragile_2023,lotfi_antifragile_2023-1,lotfi_data-driven_2024}, resilience assessment in supply chains \citep{shishodia_supplier_2022}, and robust dispatch under renewable-generation uncertainty \citep{cheng_adaptive_2018}. 
We included the remaining 17 publications based on the authors' prior knowledge of the field. These introduce robust portfolio and pathway analysis under deep uncertainty \citep{baker_finding_2017,baker_robust_2025}; addressing disruptions in gas and pipeline networks and related infrastructure \citep{zhou_integrated_2020,rqiq_impact_2020,yusta_optimal_2021,rachunok_sensitivity_2020,galinis_implications_2020}, energy and electricity supply chains \citep{bustamante_challenges_2014,panahi_data-driven_2024}, and optimization-based energy-system studies that do not use the terminology of the search query, referring, for example, to uncertainty or robustness without reference to disruptions or resilience \citep{kramer_optimization_2007,zhu_robust_2020,aghamohamadi_block-coordinate-descent_2022,zhang_hybrid_2023,li_community_2024,prasanna_kumar_metaheuristic_2024,kharazishvili2025enhancing,sun2025seismic}. They contribute disruption types, such as supply interruptions and cascading infrastructure failures, and modeling approaches that are required for \hyperref[RQ1]{RQ1} and \hyperref[RQ3]{RQ3} but are not represented in the identified set.
As a result, we selected 102 studies for inclusion in this review, and recomputed the analyses reported in Figures~\ref{fig:yearly trending} -- \ref{fig:method_uncertainty}. 

\FloatBarrier

\section{Review on disruptions and their coping strategies}\label{review of coping strategies}
Drawing on the 102 studies selected in Section~\ref{methodology}, this section provides a literature review of various sources of disruption and how disruptions and their associated levels of uncertainty have been addressed through three coping strategies:\ robustness, resilience, and antifragility.\footnote{Note that in this section, for better justification and storyline, we cite additional citations from outside of the 102 included papers (Table~\ref{tab:merged disruptions, uncertainty, coping}).} 
Moreover, we assess whether these coping strategies align with our operational definitions introduced in Section \ref{conceptual_framework}. 
For this purpose, Table \ref{tab:merged disruptions, uncertainty, coping} 
in Section~\ref{Results and Synthesis} summarizes the disruption sources, uncertainty levels, and coping strategies of the reviewed studies, which we analyze there.

\subsection{Disruption sources in energy systems.}
\label{sec:disruption_sources_review}
We use \textbf{energy system} to denote the interconnected stakeholders, infrastructures, resources, and organizations that jointly produce, deliver, and consume energy within a defined boundary. Following \citet{ramezani_approaches_2020} and \citet{usher_managing_2024}, we classify disruption sources as \textbf{endogenous} or \textbf{exogenous} using the following operational rule. A source is endogenous if it arises from elements inside the boundary (the system's assets and their operation, its consumers, its contracted suppliers and logistics, its organizational and decision processes, and its information, control, and security layer), such that system stakeholders can influence its occurrence or magnitude through their own decisions. It is exogenous if it arises from conditions outside the boundary that stakeholders cannot influence and must take as given: weather and climate, natural hazards, markets, policy and geopolitics, and shared infrastructure the system depends on but does not operate. Classification follows the origin of a disruption, not the location of its impact, and applies to each disruption factor rather than each study; when a study models both a hazard and its consequence, assign the factor to the triggering source.

The reviewed studies address two kinds of disruption sources: \textbf{discrete disruptive events} (low-probability, high-impact occurrences such as hazards, outages, or attacks) and \textbf{background variability} (continuous fluctuations in, e.g., renewable output, demand, or prices). We do not consider routine variability a disruption on its own. We include it only when a study treats it as a threat to system performance, for example, when deviations can cause infeasibility, unserved load, or failure to meet a performance target. 
We consider factors as represented in the optimization model, not as described in a study's motivation; for instance, a study motivated by a pandemic that models only scenario-dependent demand fluctuations is considered demand variability (V). We therefore tag each factor as event (E) or variability (V) in Table~\ref{tab:taxonomy}, which summarizes the taxonomy of disruption sources and the boundary criterion applied in this review.

\textbf{Internal operational (OP) disruptions} contain failures of the system's own components and uncertainty in its internal operation. Technical failures include pump, compressor, and pipeline failures \citep{zhu_robust_2020, zhou_integrated_2020, yang2026methodology}, boiler failure \citep{haas_dealing_2023}, line and gas-pipeline outages \citep{lv_two-stage_2024}, equipment faults, derating, and shutdowns \citep{johnson_antifragility_2013, gu_robust_2024, habib_robust_2025, ren_integrated_2022, oskouei_multi-stage_2023, jing2026resilience}, efficiency degradation \citep{zheng2026information, chen2026robust}, and failure propagation across coupled networks \citep{wu2025hybrid, li2026mitigating}. Operational uncertainty arises most often (in this review) from demand, which is endogenous because consumers lie within the boundary: electricity, heat, and cooling loads \citep{hosseinzadeh2026mixed, xu2026two, hadi2026robust, chen2026kullback, jia2026coordinated, zhao2025two, dangelo2026design, pradana2026unified, singh2025resilient}, charging behavior and load growth \citep{ren2026collaborative, garcia2025stochastic, xie2026data, liu2025distribution}, demand response and occupant behavior \citep{yan2026enhanced, leprince_can_2023, li_community_2024}, and supply--demand or storage mismatch \citep{drozdibob_supply_2023, hajialigol2026hierarchical}. 
\textbf{Organizational (ORG) disruptions} originate in the governance and information processes of participating actors: coordination complexity in multi-actor systems \citep{liu_multi-agent_2025, han_cooperative_2025}, privacy and information-flow constraints \citep{seyednouri2026distributed}, chain complexity and digital readiness \citep{fahad_bytes_2025}, facility-level implementation problems \citep{kramer_optimization_2007, li_hybrid_2025}, and planning and management failures \citep{kharazishvili2025enhancing}. 
\textbf{Supply-chain (SC) disruptions} arise in the system's contracted procurement and logistics: node failures and site inaccessibility in biomass logistics \citep{soren_resilient_2019, soren_resiliency_2021}, supplier financial failure, including manufacturer bankruptcy \citep{shishodia_supplier_2022, haas_dealing_2023}, post-disaster demand surges on supply \citep{scholten_building_2019}, delivery delays and lead-time variability \citep{shishodia_supplier_2022}, and demand and operational variability within the chain, including scenario-dependent waste generation in pandemic-affected healthcare-waste chains \citep{lotfi_antifragile_2023, lotfi_antifragile_2023-1, lotfi_data-driven_2024}.
\textbf{Security-related (SEC) disruptions} are attacks on the system's own cyber-physical layer, whose protection lies within stakeholders' control: false-data injection, load redistribution, man-in-the-middle, and coordinated cyber-physical attacks \citep{yaseen2026resilient, khosravi2026networked, rahim_overview_2022, li_cyber-resilient_2025, singh2025resilient, fonseca2026resilience}.

\textbf{Environmental variability (ENV)} captures continuous weather-driven uncertainty: renewable generation fluctuations and forecast errors \citep{lu_robust_2014, cheng_adaptive_2018, zhu_robust_2020, aghamohamadi_block-coordinate-descent_2022, ghahramani_addressing_2024, ghahramani_optimal_2024, singh_machine_2024, yang_shared_2025, habib_robust_2025, jin_robust_2025, kumar_optimizing_2025, lan_robust_2025, ghasemi_resilient_2025}, wind and solar variability \citep{singh2025resilient, ren2026collaborative, liu2025distribution, hosseinzadeh2026mixed, garcia2025stochastic, xie2026data, pradana2026unified, chen2026robust, dangelo2026design, sun2025two, xu2026two, hassankashi2026flexible, yan2026enhanced, chen2026kullback}, marine weather \citep{teng2026distributed}, seasonal supply--demand mismatch \citep{ren2026collaborative, jia2026coordinated}, and hydrological inflow uncertainty \citep{hajialigol2026hierarchical}. 
\textbf{Natural disasters (NAT)} are discrete hazard events: hurricanes and typhoons \citep{rachunok_sensitivity_2020, yaseen2026resilient, appiah2026optimizing, wen2025data, sui_self-sustaining_2023}, earthquakes \citep{sun2025seismic, lv_two-stage_2024}, droughts and floods \citep{soren_resilient_2019, soren_resiliency_2021}, heat waves, cold waves, and severe winters \citep{ren_optimal_2023, macmillan_microgrid_2024, zhao2025two, hajialigol2026hierarchical, li2026climate}, wildfires \citep{zhao_enhancing_2025, zhao_enhancing_2025-1, ghasemi_resilient_2025, wang2026behaviorally}, and extreme weather causing network faults \citep{han_flexibility_2025, ma_coordinated_2025, fonseca2026resilience, liang_two-stage_2024}. 
\textbf{Socio-economic (SOC) disruptions} stem from political, economic, market, and regulatory conditions \citep{ramezani_approaches_2020, usher_managing_2024}: geopolitical gas-supply risk \citep{galinis_implications_2020, yusta_optimal_2021, rqiq_impact_2020}, price and market volatility \citep{hassankashi2026flexible, ren2026collaborative, fonseca2026resilience, yan2026enhanced, seyednouri2026distributed, olleik2026planning}, interest rates \citep{hosseinzadeh2026mixed}, market-level supply shortages \citep{yang2026methodology}, social and legal conflict \citep{haas_dealing_2023}, technology adoption and policy preferences \citep{hashemizadeh2026optimal, tangi2026global}, and broader regulatory and decarbonization-pathway uncertainty \citep{kharazishvili2025enhancing, laveneziana2026potential}.
\textbf{Infrastructure breakdowns (INF)} are failures of shared infrastructure outside the system's operation: external grid unavailability, interconnection delays, and chronic outages \citep{olleik2026planning, cicek_resilience-oriented_2025}, loss of microgrid links \citep{javidsharifi2026resilience}, LNG supply-route disruption \citep{yusta_optimal_2021}, and large-scale attacks on shared infrastructure \citep{lu_combined_2023, singh_machine_2024, zhao_enhancing_2025, zhao_enhancing_2025-1}.

\begin{table}[!h]
\centering
\caption{Taxonomy of disruption sources and the boundary criterion applied in this review. Each disruption factor is assigned to exactly one category and characterized as a discrete event (E) or background variability (V).}
\label{tab:taxonomy}
\small
\begin{tabularx}{\textwidth}{@{} l >{\raggedright\arraybackslash}p{3.8cm} >{\raggedright\arraybackslash}X @{}}
\toprule
Category & Origin (boundary criterion) & Disruption factors in the reviewed literature \\
\midrule
\multicolumn{3}{@{}l}{\textbf{Endogenous: arises inside the system boundary; occurrence can be influenced by system stakeholders}} \\
\addlinespace[2pt]
OP  & The system's own assets, their operation, and its consumers
    & \textit{E:} equipment and component failure; line and pipeline outage; communication-link failure; failure propagation across coupled networks. \newline
      \textit{V:} efficiency degradation and off-design operation; electricity demand; heat and cooling demand; sector-specific loads (industrial, maritime, nonlinear); EV charging behavior and load growth; demand response and occupant behavior; supply--demand and storage mismatch; voltage instability. \\
\addlinespace[3pt]
ORG & Governance and information processes of participating actors
    & \textit{E:} implementation and facility-level failure; planning and management failure. \newline
      \textit{V:} coordination complexity among actors; privacy and information-flow constraints; chain complexity and digital readiness. \\
\addlinespace[3pt]
SC  & Contracted procurement and logistics
    & \textit{E:} logistics node failure and site inaccessibility; supplier financial failure; post-disaster demand surge on supply. \newline
      \textit{V:} delivery delays and lead-time variability; demand variability within the supply chain. \\
\addlinespace[3pt]
SEC & The system's own cyber-physical (control and data) layer
    & \textit{E:} cyberattacks on the system's control and data layer (false-data-injection, load-redistribution, man-in-the-middle, coordinated cyber-physical). \\
\midrule
\multicolumn{3}{@{}l}{\textbf{Exogenous: arises outside the system boundary; taken as given by system stakeholders}} \\
\addlinespace[2pt]
ENV & Weather and climate (continuous variation)
    & \textit{V:} renewable generation variability and forecast errors; marine and local weather conditions; seasonal supply--demand mismatch; hydrological inflow and runoff uncertainty. \\
\addlinespace[3pt]
NAT & Natural hazards (discrete events)
    & \textit{E:} hurricanes and typhoons; earthquakes; droughts and floods; heat waves, cold waves, and severe winters; wildfires; unspecified extreme weather and climate disasters. \\
\addlinespace[3pt]
SOC & Markets, policy, regulation, and geopolitics
    & \textit{E:} geopolitical supply disruption; political, economic, and regulatory shocks; upstream market supply shortages; social and legal conflict. \newline
      \textit{V:} energy price and market volatility; interest-rate and financing uncertainty; technology adoption and policy preferences; policy and decarbonization-pathway uncertainty; external resource availability. \\
\addlinespace[3pt]
INF & Shared infrastructure the system depends on but does not operate
    & \textit{E:} external grid unavailability and outages; loss of interconnection links; supply-route disruption; attacks on shared infrastructure. \newline
      \textit{V:} grid access and interconnection timing uncertainty. \\
\bottomrule
\end{tabularx}
\end{table}
\FloatBarrier

\subsection{An overview of the usage of robust optimization}
\label{robust_optimization_review}
\setlength{\parindent}{20pt}
\textbf{Worst-case} robust optimization, originating with \citet{soyster_technical_1973} and \citet{ben-tal_robust_2009}, remains foundational and is widely applied in energy contexts. Examples include max-min (or min-max) planning for post-disaster pelagic island energy systems \citep{sui_self-sustaining_2023}, resilience-oriented robust operation for Photovoltaic-battery (PV-battery) buildings \citep{liang_two-stage_2024}, integrated energy systems (IES) configuration \citep{chen2026robust}, combined robust and stochastic dispatch for networked microgrids \citep{pradana2026unified}, off-grid power-to-gas planning \citep{faisal2026robust}, and voltage-stability-aware flexible renewable scheduling \citep{hassankashi2026flexible}. Practically, these worst-case robust designs achieve security through buffers and redundancy at the cost of conservative performance margins \citep{shavazipour_multi-scenario_2021, zhang_hybrid_2023}.

According to \citet{zheng_distributionally_2024}, one limitation of robust optimization is that worst-case design strategies can become excessively pessimistic. As shown by \citet{bertsimas_price_2004}, \citet{shavazipour_multi-objective_2021}, and \citet{shavazipour2026ms2mop}, such traditional formulations often yield overly conservative and costly solutions. 
Also, identifying a single worst-case scenario is not always possible, and groups may not agree on one, particularly when multiple criteria are involved in performance evaluation. 

To mitigate the issue of solely focusing on the worst-case future parameter values (or future scenario) and to produce slightly less conservative solutions, \citet{delage_distributionally_2010} introduced the distributionally robust optimization (DRO) approach, in which a set of possible (joint) probability distributions of the uncertain parameters (also known as the ambiguity set) is considered within the optimization model, and then looking for decisions that optimize the worst-case distribution in the set. 
This approach is operationalized in energy systems through frameworks such as hybrid box-polyhedral DRO for multi-vector energy hubs \citep{zhu_robust_2020}, Wasserstein-metric distributed robust optimization for shared storage \citep{yang_shared_2025, xu2026two}. Although \citet{yang_shared_2025} used a different term for DRO, the underlying concept is similar: they solve a worst-case expectation over the corresponding ambiguity set. DRO approach is also integrated with chance-constrained methods in predictive control for congestion management \citep{omrani_dynamic_2024}, wildfire risk \citep{zhao_enhancing_2025, zhao_enhancing_2025-1}, and cyber-resilient or hybrid storage scheduling \citep{li_cyber-resilient_2025, li_hybrid_2025}. 
More recent DRO applications include Kullback-Leibler-divergence-based DRO for low-carbon multi-energy buildings \citep{chen2026kullback}, data-driven DRO with generative scenario models for highway energy planning \citep{xie2026data} and integrated electricity-gas-heat systems \citep{yan2026enhanced}, for cascading-failure recovery in coupled networks \citep{wu2025hybrid}, and bilevel DRO frameworks that treat prosumer social behavior as a further source of distributional uncertainty \citep{wang2026behaviorally, jing2026resilience,yaseen2026resilient}. All these methods (classical robust optimization, DRO, and their variants) generate a single fixed strategy before uncertainty is revealed and are therefore categorized as \textbf{static robust} methods \citep{shavazipour2026ms2mop}.

To further reduce conservatism inherent in static robust methods and to allow decisions to adapt as uncertainty is gradually revealed, \textbf{adjustable robust optimization (ARO)} methods (also called \textbf{adaptive robust}) are introduced for problems where (a part of) the decision can be postponed until further information on uncertainty parameters is revealed \citep{ben2004adjustable}. These problems involve two stages of decision-making:\ first, making optimal, so-called ``here-and-now'' decisions before receiving uncertainty information; and second, considering adjustable/adaptable contingency decisions, as ``wait-and-see'' decisions, for the worst-case scenario. The general ARO model is in a min-max-min (or max-min-max) form, where the middle max/min identifies the worst-case scenario for which the second-stage decisions are determined.   
Examples in energy systems include adaptive robust coordination for electricity-hydrogen islands \citep{gu_robust_2024}, two-stage robust configuration of storage in port multi-energy systems \citep{ma_coordinated_2025}, robust mixed integer second-order conic programming for prosumers day-ahead scheduling \citep{habib_robust_2025}, adaptive robust optimization for flexible-renewable systems on software-defined networks \citep{jin_robust_2025}, and multi-carrier worst-case feasibility in integrated electric-heat-gas systems. 
Moreover, to address uncertainties in energy prices and energy hub system loads, \citet{aghamohamadi_block-coordinate-descent_2022} develop a two-stage adaptive robust optimization model as a tri-level min-max-min problem. 
They use uncertainty budgets to keep planning models feasible even when conditions deviate from expectations. 
As a result, the system achieves guaranteed feasibility while still incurring a moderate increase in overall cost. 
Furthermore, \citet{lan_robust_2025} allow adjustment of the level of conservatism in day-ahead energy scheduling by setting the maximum allowable deviation for uncertain parameters.

Recent applications extend ARO toward multi-stage and distributed settings: \citet{jia2026coordinated} applied multi-stage settings with CVaR tail-risk control for seasonal hydrogen and cold-energy scheduling; \citet{seyednouri2026distributed} coordinate distributed stakeholder in a district heating via alternating direction method of multipliers (ADMM) decomposition under renewable and demand uncertainty, and \citet{wen2025data} embed ARO within a stochastic outer layer through a tri-layer min-max-min model for typhoon-resilient hydrogen–electricity planning, bridging ARO and data-driven scenario generation. A related but distinct non-probabilistic approach to adaptive robustness is \textbf{Information Gap Decision Theory} (IGDT), which, rather than minimizing worst-case cost over an uncertainty set, maximizes the tolerable deviation radius from nominal conditions while still guaranteeing a satisfactory outcome. This formulation is applied to bilevel electricity–heat IES planning \citep{zheng2026information}, combined planning–operation in P2G microgrids \citep{hadi2026robust}, two-stage restoration strategies for IES \citep{jing2026resilience}, and two-stage dispatch combining IGDT for renewable uncertainty with fuzzy chance constraints for load uncertainty \citep{sun2025two}.

Although ARO methods enable adaptability in two-stage decision-making problems, they still pursue worst-case optimality, i.e., finding the best adaptable second-stage decision for the worst-case scenario. Such an adjustable decision is not optimal if a non-worst-case scenario occurs, nor is the first-stage decision implemented. To address this limitation, \citet{shavazipour_multi-objective_2021, shavazipour2026ms2mop} introduce two- and multi-stage multi-scenario optimization approaches to identify optimal first-stage decisions, combined with second-stage adaptation decisions, for multiple future scenarios. In this framework, decisions at all stages are robust across all considered scenarios (multi-scenario robustness), including the worst case, rather than optimizing for it alone. In other words, beyond the worst case, the initial first-stage decisions yield optimal combinations with adaptive second-stage decisions across all considered scenarios. 
Practical approximations of this multi-scenario ideal appear in receding-horizon planning frameworks that update decisions as new scenario information evolves \citep{olleik2026planning}, and in two-stage stochastic models that construct scenario trees explicitly covering both typical and extreme future conditions \citep{zhao2025two}. While these approaches do not achieve full multi-scenario robustness in the Shavazipour sense, they move beyond reliance on a single worst case by considering several possible future scenarios when making decisions.

Apart from the conventional (min-max) worst-case robustness definition, \citet{lempert_shaping_2003} define robustness as satisfaction across a wide range of scenarios, particularly when no feasible worst-case solution exists (or it is extremely expensive). We call this definition \textbf{flexible robustness}. 
\citet{lempert_managing_2007} demonstrate that robust strategies (those achieving satisfactory performance across many futures or scenarios) often surpass optimal or ``precautionary'' ones under nonlinear risks.  
In this regard, \citet{kalra_agreeing_2014} introduce the ``agreeing on robust decisions'' framework, which operationalizes iterative stress-testing before assigning probabilities, consistent with Walker’s ``explore-test-adapt'' paradigm \citep{walker_adapt_2013}. This forms the basis for later robust pathway analyses \citep{baker_robust_2025}.
These methodological studies bridge conceptual and operational notions of robustness, creating a foundation for their application in energy policy design. 
In particular, adaptive robust formulations for multi-objective dispatch extend Baker’s non-probabilistic treatment of uncertainty, illustrating how these conceptual advances translate into practical decision-making tools \citep{baker_finding_2017, cheng_adaptive_2018}.

Building on these foundations, the flexible robustness tradition finds its most complete recent operational expression in \textbf{DMDU frameworks}, which directly inherit Walker's explore-test-adapt logic and Kalra's stress-testing-before-probability principle. In DMDU, no probability distribution is assigned to futures; instead, robustness is identified by exploring thousands of sampled scenarios and finding which strategies remain satisfactory across the widest range of conditions. \citet{tangi2026global} apply this approach to water-energy planning on small islands, sampling across deep uncertainty in population trajectories, fuel prices, desalination efficiency, and stakeholder preferences, using global sensitivity analysis and scenario discovery to identify designs that remain robust across plausible futures rather than against a single worst case.
A related group of studies implements the scenario-satisficing spirit of flexible robustness, consistent with \citet{lempert_managing_2007}'s finding that satisfactory performance across many futures often outperforms optimality under a single assumed future. \citet{laveneziana2026potential} use scenario-based transition planning across multiple biomethane pathways to identify strategies robust to supply discontinuities. \citet{hashemizadeh2026optimal} apply inverse multi-objective robust optimization with Taguchi robust design and NSGA-II to derive urban renewable energy policies that perform satisfactorily under market volatility and climate vulnerability, while \citet{dangelo2026design} assess design robustness by testing them against representative historical weather scenarios, without relying on probabilistic scenario weights.
Two further studies address uncertainty through alternative formal representations rather than through scenario-satisficing. \citet{hosseinzadeh2026mixed} use possibilistic programming to handle imprecise parameters in solar power plant (CSP) planning, and \citet{liu2025distribution} combine fuzzy membership functions with grey system theory to plan distribution networks under qualitative vagueness and sparse data. While these approaches share with flexible robustness, they rely on formal imprecision formalisms rather than explicit multi-scenario satisficing, and sit at the boundary between the two robustness traditions.

Across the reviewed literature, robustness is operationalized through two broad definitions. Worst-case robustness (including classical robust optimization, DRO, ARO, and IGDT) prioritizes guaranteed feasibility or optimality under the worst conditions, at the cost of conservatism. Flexible robustness (implemented through DMDU, scenario-satisficing, and formal imprecision formalisms) prioritizes satisfactory performance across many plausible futures, and is most appropriate when probability distributions over uncertain parameters are unavailable, contested, or insufficiently supported by data. Multi-stage multi-scenario approaches sit between these two definitions: they generate decisions feasible across all considered scenarios, including the worst case, but condition their recommendations on the full scenario set rather than on worst-case optimality alone. Collectively, these approaches reflect a methodological progression from conservative worst-case guarantees toward more adaptive and scenario-aware decision support, driven by the recognition that neither a single worst-case scenario nor a single probability distribution adequately captures the uncertainty facing energy system planners. We draw only on our observations from the reviewed publications as an introduction to coping strategies for disruptions in energy systems, and we do not aim to provide a comprehensive review of robustness; interested readers are referred to dedicated review studies \citep{gabrel_recent_2014, yanikouglu2019survey, conejo_robust_2022, bertsimas2022robust}.

\subsection{An overview of the usage of resilience}
Resilience appears as a broad, systematic property of a system in \citet{rachunok_sensitivity_2020}, described as an emergent outcome of a system’s sensing, forecasting, learning, and adaptation in response to disruptions. This framing examines infrastructure networks' behavior under different disaster impacts, showing resilience through recovery patterns and system responses. 
In supply chain contexts, \citet{soren_resilient_2019, soren_resiliency_2021} characterize resilience as the capability to return to an original or more desirable state after unexpected risks while maintaining production. \citet{shishodia_supplier_2022} refine this at the supplier level by defining resilience as the ability to reduce vulnerability or respond effectively to risks, turning these properties into measurable factors for supplier assessment. \citet{lotfi_antifragile_2023, lotfi_antifragile_2023-1} conceptually define resilience as maintaining the condition while flexibly responding to disruptions, and apply it to network design through adjustable capacities and scenario-based planning.

Where disruption arises from weather variability and renewable intermittency, resilience is most commonly defined as the ability to maintain energy supply continuity and minimize load shedding under probabilistically modeled uncertainty. In practice, \citet{galinis_implications_2020} link resilience to energy security, where uninterrupted supply and resistance to disruptions are essential components of energy security. In regional IES, \citet{ren_integrated_2022} define resilience as the ability to survive and maintain energy supply during severe external disruptions. They operationalize this definition through load-shedding reductions, backup thermal storage, and reliability simulations. Similarly, \citet{ghasemi_resilient_2025} demonstrate weather-related resilience by reducing load shedding across hurricane scenarios through optimization of line hardening, distributed generation, storage, and tie-switch installation. 
\citet{macmillan_microgrid_2024} link resilience to microgrid service continuity under climate-driven uncertainty, quantifying it through resilience thresholds and load loss reductions. In energy system planning, \citet{zhang_exploring_2025} consider average energy shortage as the key criterion for selecting the most resilient system design under renewable fluctuations. \citet{li_hybrid_2025} also integrate storage management with emergency backup to maintain continuous, efficient operation during challenging low-generation periods, enhancing dairy farm resilience against energy shortages. \citet{kumar_optimizing_2025} express resilience through probabilistic capacity margins. \citet{ghahramani_addressing_2024} treat resilience as an outcome of robust optimization in isolated mining systems by examining performance reliability under uncertainty and the reliable supply of electricity, heat, and water under different risk strategies.

For rare but high-impact events, resilience is operationalized through pre-event hardening decisions along with post-event recovery dispatch. This enables evaluation against scenarios that explicitly represent hazard severity. IES addresses seismic disruptions through a two-stage resilience model that combines pre-earthquake infrastructure hardening with post-event multi-energy coordinated dispatch to reduce discontinuities in electricity, gas, and heat loads \citep{sun2025seismic}. \citet{zhao_enhancing_2025, zhao_enhancing_2025-1} define resilience as the ability to forecast, withstand, and recover from disruptions and use this definition to evaluate critical-load continuity and domino effects within wildfire-aware dispatch models. 
Climate-induced heat waves represent another disruption category: \citet{zhao2025two} translate heat-wave scenarios derived from shared socioeconomic pathways into two-stage stochastic planning for smart buildings, demonstrating that climate-resilient capacity planning reduces heating equipment requirements while explicitly protecting against extreme-temperature events. At the district-building level, hierarchical reinforcement learning and model predictive control (RL-MPC) frameworks help buildings stay thermally resilient during heat waves by combining local Long-Short-Term Memory (LSTM)-based MPC for heating, ventilation, and air conditioning (HVAC) control with district-level reinforcement learning to manage shared storage \citep{hajialigol2026hierarchical}.

In cyber-physical infrastructures, resilience is the ability to detect, contain, and recover from attacks or cascading failures without losing critical service, and (among the reviewed studies) it is operationalized through two-stage defensive frameworks and recovery optimization. \citet{li_cyber-resilient_2025} evaluate resilience by testing whether the system can continue operating securely under false-data-injection attacks, using a two-stage framework in which defensive preparation precedes real-time corrective response. \citet{wu2025hybrid} extend this to multi-network systems by combining generative adversarial networks (GANs) to simulate realistic fault scenarios, graph neural networks (GNNs) to model spatiotemporal fault propagation across coupled networks, and DRO to optimize recovery strategies under uncertain fault behavior. \citet{khosravi2026networked} further operationalize cyber-physical resilience through AI-based hierarchical deep-learning frameworks that detect cyberattacks and operational irregularities in networked microgrids, supporting adaptive real-time energy management and recovery. Where the disruption source is an infrastructure fault rather than a deliberate attack, \citet{jing2026resilience} model resilience as the ability to restore load supply by optimizing repair sequences, topology reconfiguration, and integrated demand response under worst-case repair-time uncertainty, using ADMM-based decentralized coordination among system stakeholders. \citet{lv_two-stage_2024} similarly determine optimal additional configuration and scheduling plans for an IES restoration through a two-stage resilience optimization model. Under combined hurricane and cyberattack scenarios, \citet{yaseen2026resilient} operationalize resilience through DRO and CVaR-constrained real-time control, evaluating islanding success rate, voltage stability, and recovery time as joint resilience metrics.

Beyond physical disruptions, resilience also addresses resource shortages, geopolitical pressures, and infrastructure isolation, with the main goal of maintaining continuous supply rather than recovering quickly. At the policy level, \citet{kharazishvili2025enhancing} extend energy-security resilience to businesses under geopolitical threats such as dependence on Russian energy supplies and the impacts of the Ukraine war, using an integrated index that links threat probability, infrastructure vulnerability, and adaptive response strategies. In pipeline infrastructure, physical linepack provides a passive resilience buffer: gas stored within pipelines can absorb short-term supply disruptions without requiring active optimization, and its contribution to system reliability can be quantified through sequential Monte Carlo simulation \citep{yang2026methodology}.

For island systems, resilience closely depends on maintaining essential services despite geographic isolation and limited access to resources. \citet{sui_self-sustaining_2023} define ``resource supply resilience'' as the ability to maintain electricity, cold storage, and water supply through coordinated mobile multi-energy storage after disasters. Similarly, \citep{appiah2026optimizing} quantify island energy-security resilience under hurricane exposure using a ``3R'' metric covering reliability, resilience, and renewability, while \citet{fonseca2026resilience} translate resilience into Hours of Autonomy of Critical Power (HACP) and Value of Lost Load (VoLL) for PV and battery sizing. Extending this perspective to long-term uncertainty, \citep{tangi2026global}  examine water--energy resilience on small islands under deep uncertainty, identifying renewable-energy and desalination configurations that remain viable across uncertain population trajectories, fuel prices, and stakeholder preferences. In cascade hydropower scheduling, resilience is represented by scheduling elasticity, where allowing larger deviations from planned power output helps reservoirs absorb correlated runoff forecast errors and reduce the risk of leakage and energy shortage \citep{li2026mitigating}.

At the urban and city scale, resilience is evaluated as a system-level property across energy supply, transmission, storage, and infrastructure, with critical-load protection and cost efficiency as primary design targets. \citet{ren_optimal_2023} extend this framing to resilient cities by integrating resilience evaluation factors and marginal cost analyses to ensure critical loads remain satisfied during natural disasters, allowing assessment of both how well a city's energy system withstands disruptions and the additional cost of resilience. Empirically, \citet{li2026climate} measure urban energy system resilience across some Chinese cities using a composite, multi-dimensional index and identify cross-regional power transmission as a key mechanism that moderates the impact of climate-related risk on urban energy supply and consumption.

At distributed and smaller scales, resilience is operationalized through the ability of individual microgrids, communities, and mobile systems to maintain operational continuity under crisis conditions, with metrics centered on load-not-served, recovery speed, and supply-demand balance. 
For networked microgrids, resilience is evaluated under crisis conditions using multi-agent reinforcement learning frameworks that coordinate decentralized energy dispatch and recovery \citep{singh2025resilient} and scenario-based multi-objective dispatch that explicitly minimizes load-not-served during natural-disaster outages \citep{javidsharifi2026resilience}. For mobile energy systems such as all-electric ships, resilience is achieved through distributed energy management that maintains supply-demand balance under concurrent marine weather, propulsion, and operational disturbances \citep{teng2026distributed}.
At smaller scales, \citet{cicek_resilience-oriented_2025} defines resilience as the ability to recover quickly and smoothly from unexpected interruptions, demonstrated through uninterrupted operation during outages.

Overall, the reviewed works show that resilience evolves from an emergent system (descriptive) property into a measurable, disruption-specific capability. Across natural weather hazards, extreme events, cyber-physical threats, supply disruptions, and urban-scale planning contexts, resilience is operationalized through indicators tailored to the disruption type: load shedding and energy shortages for weather and renewable variability, load limits and recovery time for seismic and wildfire events, service continuity and attack detection for cyber-physical contexts, autonomy hours, or supply reliability for resource and island systems.

\subsection{An overview of the usage of antifragile concepts}
Antifragility was first defined as ``gaining from disorders'' by \citet{taleb_things_2012} and positioned beyond robustness and resilience. 
Fragile systems collapse under stress, robust systems stay unchanged, resilient systems recover, and antifragile systems improve. \citet{taleb_mathematical_2013} state that a resilient policy returns a system to normal after a shock, whereas antifragility uses disruptions as a mechanism for improvement. 
This conceptualization is formalized through a system dynamics model in which stress may either reduce or increase performance, with a reinforcing loop capturing performance growth in hazardous environments \citep{johnson_antifragility_2013}.
In collaborative business ecosystems, antifragility is an emerging concept for understanding organizational behavior under disruption, distinguishing fragile systems (destroyed by shocks), robust systems (remain steady), resilient systems (recover), and antifragile systems (absorb shocks and improve afterward) \citep{ramezani_approaches_2020}. 

In optimizing renewable energy systems, antifragility appears as a quantitative design concept: systems that benefit from randomness and unexpected events in their quantity of interest \citep{taleb_things_2012}. Following Taleb's heuristic, a fragile system has a concave response to variability  (increasing variability produces more harm than benefit), whereas an antifragile system has a convex response (increasing variability produces more gain than harm) \citep{taleb_things_2012, ramezani_approaches_2020, coppitters_optimizing_2023}. 
Antifragility is associated with skewed performance distributions and increasing probability density in the gain domain as uncertainty rises. \citet{coppitters_optimizing_2023} operationalize this by optimizing the skewness of the outcome distribution and examining how fixed designs respond when the disruption of all uncertain inputs is doubled.

In supply chain network design, antifragility is approximated through proxy indicators. In this context, designers aim to enhance facility capabilities to leverage stressors, fluctuations, and shocks \citep{asadi_robust_2022, babaei_branch_2022}. 
\citet{lotfi_antifragile_2023-1} combine antifragility, sustainability, and agility by modeling how learning affects variable parameters through an antifragility coefficient that quantifies the rate at which the supply chain improves over time; learning mechanisms such as IoT-enabled visibility and blockchain-enabled transparency act as antifragility drivers that lower variable costs over time.
Similar models adapt the experience-curve effect and blockchain as antifragility elements for healthcare waste supply chain network design \citep{lotfi_antifragile_2023}, and for viable supply chain design, where blockchain and open innovation fill the same role \citep{lotfi_data-driven_2024}.
Across these models, adding antifragility constraints reduces total cost relative to models without them. 

The reviewed studies thus operationalize antifragility in three ways: through the response of a design's outcome distribution to increases uncertainty \citet{coppitters_optimizing_2023}; through proxy indicators of cumulative improvement, such as learning-rate coefficient \citep{lotfi_antifragile_2023-1}, experience-curve cost reductions
\citep{lotfi_antifragile_2023}, and technology-enabled adaptation \citep{lotfi_data-driven_2024}; and through conceptual descriptions without quantitative metrics \citep{ramezani_approaches_2020, johnson_antifragility_2013}. None of these approaches propose a working definition and a paired test for antifragility in energy systems.

\section{Synthesis}\label{Results and Synthesis}
\raggedright
\justifying
In this section, we report the results and findings from the reviewed studies, focusing on the interrelationships among key concepts, including disruption sources, their associated uncertainty levels, and how they are addressed. By reporting descriptive statistics and frequency patterns, we address the RQs introduced earlier. 

\subsection{Uncertainty levels by disruption source.}
\setlength{\parindent}{20pt}
Among the 102 reviewed studies (cf.\ Sections~\ref{methodology} and~\ref{review of coping strategies}), some do not explicitly specify the uncertainty level, the disruption source, or both. We therefore classify each study independently of the method it uses: uncertainty levels follow the definitions in Section~\ref{conceptual_framework}, which draw on the uncertainty-classification literature \citep{walker_defining_2003, courtney1997strategy, kwakkel2010classifying, shavazipour_multi-objective_2021}, and disruption factors are assigned to categories by the boundary rule in Section~\ref{sec:disruption_sources_review} (Table~\ref{tab:taxonomy}). Table~\ref{tab:merged disruptions, uncertainty, coping} reports each study's resulting uncertainty level, coping strategies, and disruption-source categories.
Where a study addresses multiple uncertain elements that correspond to different uncertainty levels, we assign the study the highest (i.e., most severe) level among them. We adopt this maximum-level rule because our aim (\hyperref[RQ3]{RQ3}) is to guide the choice of coping strategy. Assigning a lower level might result in a strategy that cannot handle the deepest uncertainty in the study. The maximum-level rule, at worst, suggests a more conservative strategy than the milder uncertainties need.
Under this rule, 48 studies are classified as mild, 32 as moderate, and 22 as deep uncertainty.
A tick under coping strategies indicates that the study claims to consider that strategy, i.e.\ uses the term for its own approach or results; whether the strategy is actually implemented is examined in Section~\ref{claim_vs_reality}.

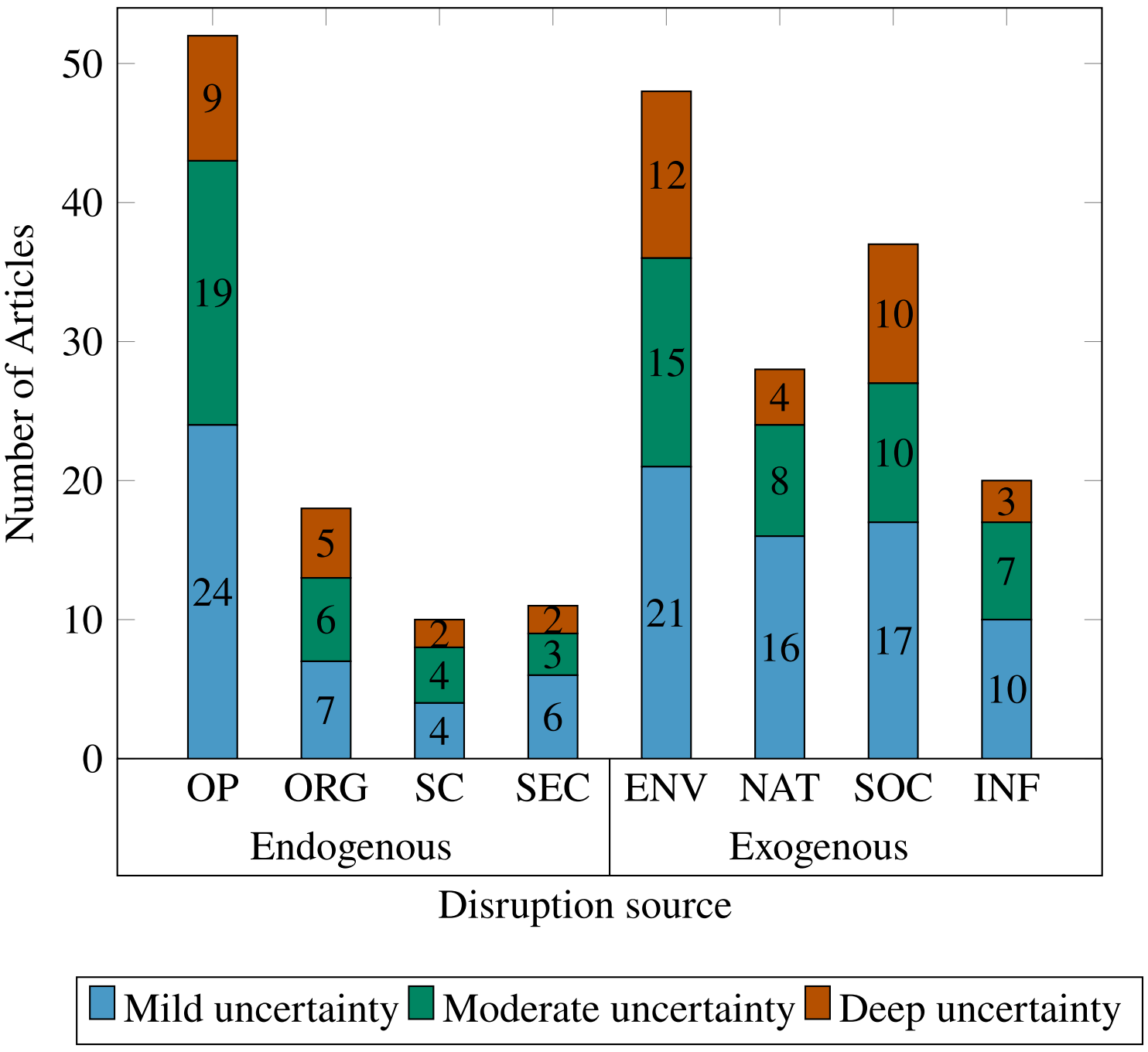
\begin{figure}[!htbp]
\centering
\begin{tikzpicture}
\begin{axis}[
    ybar stacked,
    bar width=12pt,
    width=10cm,
    height=8cm,
    ylabel={Number of Articles},
    symbolic x coords={OP,ORG,SC,SEC,ENV,NAT,SOC,INF},
    xtick=data,
    ymin=0,
    ymax=54,
    enlarge x limits=0.12,
    legend style={at={(0.5,-0.29)},anchor=north,legend columns=3},
    cycle list = {
        {fill=SkyBlue!85!black},
        {fill=BluishGreen!85!black},
        {fill=Vermillion!85!black},
    },
]

\addplot+[ybar stacked, nodes near coords, point meta=explicit symbolic]
coordinates {
    (OP, 24) [24]
    (ORG,7) [7]
    (SC,4) [4]
    (SEC,6) [6]
    (ENV,21) [21]
    (NAT,16) [16]
    (SOC,17) [17]
    (INF,10) [10]
};

\addplot+[ybar stacked, nodes near coords, point meta=explicit symbolic]
coordinates {
    (OP, 19) [19]
    (ORG,6) [6]
    (SC,4) [4]
    (SEC,3) [3]
    (ENV,15) [15]
    (NAT,8) [8]
    (SOC,10) [10]
    (INF,7) [7]
};

\addplot+[ybar stacked, nodes near coords, point meta=explicit symbolic]
coordinates {
    (OP, 9) [9]
    (ORG,5) [5]
    (SC,2) [2]
    (SEC,2) [2]
    (ENV,12) [12]
    (NAT,4) [4]
    (SOC,10) [10]
    (INF,3) [3]
};

\legend{Mild uncertainty, Moderate uncertainty, Deep uncertainty}

\path (axis cs:SEC,0) --
      coordinate[pos=0.5] (separator)
      (axis cs:ENV,0);
\end{axis}
\node[below] at (2,-0.5) {Endogenous};
\node[below] at (6,-0.5) {Exogenous};
\draw (separator) -- ++(0,-1cm);
\draw (0,0) -- (0,-1) -- (8.42,-1) -- (8.42,0);
\node[below] at (4,-1) {Disruption source};
\end{tikzpicture}

\caption{Stacked bar chart of uncertainty levels by disruption source (from left to right: internal operational (OP), organizational (ORG), supply-chain (SC), and security-related (SEC) disruptions as endogenous sources, and environmental (ENV), natural-disaster (NAT), socio-economic (SOC), and infrastructure-breakdown (INF) disruptions as exogenous sources; see Table~\ref{tab:taxonomy}). Each study is counted once in every category in which it models at least one disruption factor, with its assigned uncertainty level. Bar heights indicate how often each source is studied in the reviewed literature, not how frequent or predictable it is in practice.}
\label{fig:subdisruptions_uncertainty_levels}
\end{figure}

For each of the eight categories in Table~\ref{tab:taxonomy}, Figure~\ref{fig:subdisruptions_uncertainty_levels} (derived from Table~\ref{tab:merged disruptions, uncertainty, coping}) shows the number of studies that model at least one disruption factor in that category, broken down by uncertainty level (\hyperref[RQ1]{RQ1}). A study is counted once in every category it addresses, each time with its assigned uncertainty level; a study covering three categories therefore contributes three counts. Two studies \citep{zhang_exploring_2025, faisal2026robust} do not model a specific disruption source and are not counted. 
According to this figure, exogenous sources are studied more often than endogenous ones (133 versus 91 study--category counts). The single most frequently studied category, however, is endogenous: internal operational disruptions (OP, 52 studies), driven largely by demand uncertainty and equipment failures. Among exogenous sources, environmental variability (ENV, 48) is studied most often, followed by socio-economic risks (SOC, 37), natural disasters (NAT, 28), and infrastructure breakdowns (INF, 20). Organizational (ORG, 18), security-related (SEC, 11), and supply-chain (SC, 10) disruptions receive the least attention among the reviewed studies.
Most study--category counts fall under mild or moderate uncertainty (177 of 224), whereas deep uncertainty is assumed more often for exogenous sources (29 counts) than for endogenous ones (18). Relative to how often each source is studied, deep uncertainty is most common for ORG (28\%), SOC (27\%), and ENV (25\%), and least common for NAT (14\%) and INF (15\%). The low share for natural disasters is notable: although such events are rare and hard to predict, they are typically modeled with probabilistic hazard, placing them under mild or moderate uncertainty. These patterns therefore reflect modeling choices in the literature rather than evidence about how predictable each source is in practice.

\begin{table}[!htbp]
\centering
\scriptsize
\setlength{\tabcolsep}{3pt}
\caption{Classification by the levels of uncertainty, coping strategies, and disruption sources (from left to right: internal technical and operational failures (OP), endogenous disruptions are organizational- (ORG), supply-chain- (SC), and security-related (SEC) risks, and exogenous disruptions are environmental- (ENV), natural-disasters- (NAT), socio-economic- (SOC) related risks, and infrastructure breakdown (INF) risks, respectively). References are ordered by year.}
\label{tab:merged disruptions, uncertainty, coping}
\renewcommand{\arraystretch}{1}
\begin{tabular}{|l|c|c|c|c|c|c|c|c|c|c|c|c|c|c|c|}
\hline
\multicolumn{2}{|c|}{} & \multicolumn{3}{c|}{Uncertainty levels} & \multicolumn{3}{c|}{Coping strategies} & \multicolumn{4}{c|}{Endogenous disruptions} & \multicolumn{4}{c|}{Exogenous disruptions} \\\hline
\textbf{Article} & \textbf{Year} & \textbf{Mild} & \textbf{Moderate} & \textbf{Deep} &
\textbf{Robustness} & \textbf{Resilience} & \textbf{Antifragility} &
\textbf{OP} & \textbf{ORG} & \textbf{SC} & \textbf{SEC} & \textbf{ENV} & \textbf{NAT} & \textbf{SOC} & \textbf{INF} \\ \hline

\citet{kramer_optimization_2007} & 2007& \checkmark & – & – & – & – & –& – & \checkmark & – & – & – & – & – & – \\ \hline
\citet{lempert_managing_2007} & 2007 & – & \checkmark & – & \checkmark & – & – & –& – & – & – & \checkmark & – & – & – \\ \hline
\citet{johnson_antifragility_2013} & 2013& \checkmark & – & – & – & – & \checkmark & \checkmark & \checkmark & – & – & \checkmark & – & – & – \\ \hline
\citet{bustamante_challenges_2014} & 2014& \checkmark & – & – & – & – & – & –& – & \checkmark & – & – & – & \checkmark & – \\ \hline
\citet{kalra_agreeing_2014} & 2014& – & – & \checkmark & \checkmark & – & – & –& – & – & – & \checkmark & – & \checkmark & – \\ \hline
\citet{drouet_selection_2015} & 2015& – & – & \checkmark & \checkmark & – & – & –& – & – & – & \checkmark & – & \checkmark & – \\ \hline
\citet{baker_finding_2017} &2017 & – & – & \checkmark & \checkmark & – & – & –& – & – & – & – & – & \checkmark & – \\ \hline
\citet{cheng_adaptive_2018} &2018 & – & – & \checkmark & \checkmark & – & – & – & – & – & – & \checkmark & – & – & – \\ \hline
\citet{sharmina_envisioning_2019} &2019&  – & – & \checkmark & \checkmark & – & – & –& – & – & – & \checkmark & – & \checkmark & – \\ \hline
\citet{soren_resilient_2019}      & 2019& – & \checkmark & – & – & \checkmark & –& \checkmark  & – & \checkmark & – & – & \checkmark & – & – \\ \hline
\citet{galinis_implications_2020} & 2020& \checkmark & – & – & – & \checkmark & – & –& – & – & – & – & – & \checkmark & – \\ \hline
\citet{rachunok_sensitivity_2020} & 2020& \checkmark & – & – & – & \checkmark & – & –& – & – & – & – & \checkmark & – & \checkmark \\ \hline
\citet{rqiq_impact_2020}          & 2020& \checkmark & – & – & – & – & – & –& – & – & – & – & \checkmark & \checkmark & --\\ \hline
\citet{zhou_integrated_2020}      & 2020& \checkmark & – & – & \checkmark & – & – & \checkmark & – & – & \checkmark & – & – & – & – \\ \hline
\citet{zhu_robust_2020}           & 2020& – & \checkmark & – & \checkmark & – & – & \checkmark & \checkmark & – & – & \checkmark & – & \checkmark & – \\ \hline
\citet{soren_resiliency_2021} & 2021& \checkmark & – & – & – & \checkmark & – & \checkmark & – & \checkmark & – & – & \checkmark & – & – \\ \hline
\citet{yusta_optimal_2021}    & 2021& – & \checkmark & – & – & – & – & – & – & – & – & – & – & \checkmark & \checkmark \\ \hline
\citet{aghamohamadi_block-coordinate-descent_2022} & 2022& – & – & \checkmark & \checkmark & – & – & – & – & – & – & \checkmark & – & \checkmark & – \\ \hline
\citet{ren_integrated_2022} & 2022& – & – & \checkmark & – & \checkmark & – & $\checkmark$  & – & – & \checkmark & \checkmark & – & – & \checkmark \\ \hline
\citet{shishodia_supplier_2022} & 2022& \checkmark & – & – & – & \checkmark & – & – & – & \checkmark & – & – & – & \checkmark & – \\ \hline
\citet{coppitters_optimizing_2023} & 2023& – & – & \checkmark & – & – & \checkmark & –& – & – & – & \checkmark & – & \checkmark & – \\ \hline
\citet{haas_dealing_2023}        & 2023&  – & – &  \checkmark & – & – & – & \checkmark & – & \checkmark & – & – & – & \checkmark & – \\ \hline
\citet{leprince_can_2023}        &2023&  – & \checkmark & – & – & \checkmark & – & \checkmark& -- & – & – & – & – & – & – \\ \hline
\citet{lotfi_antifragile_2023}   & 2023& – & \checkmark & – & \checkmark & \checkmark & \checkmark & –& – & \checkmark & – & – & – & -- & – \\ \hline
\citet{lotfi_antifragile_2023-1} & 2023& – & \checkmark & – & \checkmark & \checkmark & \checkmark & –& – & \checkmark & – & – & – & -- & – \\ \hline
\citet{lu_combined_2023}         & 2023& \checkmark & – & – & \checkmark & – & – & –& – & – & \checkmark & \checkmark & \checkmark & – &  \checkmark  \\ \hline
\citet{oskouei_multi-stage_2023} &2023&  \checkmark & – & – & \checkmark & \checkmark & – & \checkmark & – & – & \checkmark & \checkmark & – & – & \checkmark \\ \hline
\citet{ren_optimal_2023}         &2023&  – & – & \checkmark & – & \checkmark & – & –& – & – & – & \checkmark & \checkmark & – & – \\ \hline
\citet{sui_self-sustaining_2023} &2023&  – & – & \checkmark & \checkmark & \checkmark & – & – & – & – & – & – & \checkmark & – & -- \\ \hline
\citet{zhang_hybrid_2023}        & 2023& \checkmark & – & – & \checkmark & – & – & –& – & – & – & \checkmark & – & \checkmark & – \\ \hline
\citet{ghahramani_addressing_2024} & 2024 & – & – & \checkmark & \checkmark & – & – &\checkmark & \checkmark & – & – & \checkmark & – & – & – \\ \hline
\citet{ghahramani_optimal_2024} & 2024 & \checkmark & – & – & – & \checkmark & – & –& \checkmark & – & – & \checkmark & – & – & – \\ \hline
\citet{gu_robust_2024} & 2024 & – & – & \checkmark & \checkmark & – & – & \checkmark & \checkmark & – & – & – & \checkmark &  – & \checkmark \\ \hline
\citet{li_community_2024}      & 2024 & – & – & \checkmark & – & – & – &\checkmark & -- & – & – & – & – & – & – \\ \hline
\citet{liang_two-stage_2024}      & 2024& \checkmark & – & – & \checkmark & \checkmark & – & –& – & – & – & – & $\checkmark$ & – & \checkmark \\ \hline
\citet{lotfi_data-driven_2024} & 2024&  –& \checkmark &  – & \checkmark & \checkmark & \checkmark & –& \checkmark & \checkmark & – &– &  –  & –  &  –\\ \hline
\citet{lv_two-stage_2024}         & 2024& – & \checkmark & – & – & \checkmark & – & \checkmark & – & – & – & \checkmark & \checkmark & – & \checkmark \\ \hline
\citet{macmillan_microgrid_2024}  & 2024& \checkmark & – & – & – & \checkmark & – & \checkmark & – & – & – & \checkmark & $\checkmark$ & – & – \\ \hline
\citet{omrani_dynamic_2024}       & 2024 & \checkmark & – & – & \checkmark & – & – & – & –& – & – & \checkmark & – & \checkmark & – \\ \hline
\citet{panahi_data-driven_2024} & 2024&  \checkmark & – & – & – & \checkmark & – & –& – & \checkmark & – & – & \checkmark & \checkmark & \checkmark \\ \hline
\citet{prasanna_kumar_metaheuristic_2024} & 2024& \checkmark & – & – & – & – & – & – & – & – & \checkmark & – & – & – & – \\ \hline
\citet{singh_machine_2024} & 2024 & – & \checkmark & – & \checkmark & – & – & –& – & – & \checkmark & \checkmark & \checkmark & – &  \checkmark  \\ \hline
\citet{wang_analysis_2024} & 2024 & – & \checkmark & – & \checkmark & – & – & –& -- & – & – & \checkmark & – & \checkmark & – \\ \hline
\citet{baker_robust_2025} & 2025 & – & – & \checkmark & \checkmark & – & – & –& – & – & – & – & – & \checkmark & – \\ \hline
\citet{cicek_resilience-oriented_2025} & 2025 & \checkmark & – & – & – & \checkmark & – & \checkmark  & – & – & – & – & – & – & \checkmark \\ \hline
\citet{fahad_bytes_2025}       & 2025   & \checkmark & – & – & – & – & – & \checkmark & \checkmark& – & – & – & – & \checkmark & – \\ \hline
\citet{garcia2025stochastic} & 2025 & $\checkmark$ & - & -& - & - & -& $\checkmark$ & - & - & -& $\checkmark$ & - & -- & -\\ \hline
\citet{ghasemi_resilient_2025} & 2025 & \checkmark & – & – & – & \checkmark & – & – & -- & – & – & \checkmark & \checkmark & – & \checkmark \\ \hline
\citet{habib_robust_2025} & 2025 & – & \checkmark & – & \checkmark & \checkmark & – & \checkmark & \checkmark & – & – & \checkmark & – & – & – \\ \hline
\citet{han_cooperative_2025}   & 2025   & – & – & \checkmark & \checkmark & \checkmark & – & \checkmark & \checkmark & – & – & \checkmark & – & – & – \\ \hline
\citet{han_flexibility_2025}    & 2025  & \checkmark & – & – & – & – & – & \checkmark  & – & – & – & – & \checkmark & – & \checkmark \\ \hline
\citet{hou_future-powered_2025} & 2025 & \checkmark & – & – & – & – & – & –& \checkmark & – & – & \checkmark & – & \checkmark & – \\ \hline
\citet{jin_robust_2025} & 2025 & – & – & \checkmark & \checkmark & – & – & \checkmark & \checkmark & – & – & \checkmark & – & \checkmark & – \\ \hline
\citet{kharazishvili2025enhancing}& 2025 & $\checkmark$ & – & –& – & $\checkmark$ & –& – & $\checkmark$ & – & –&– & – & $\checkmark$ & –\\ \hline
\citet{kumar_optimizing_2025} & 2025 & – & \checkmark & – & – & \checkmark & – & –& – & – & – & \checkmark & - & \checkmark & \checkmark \\ \hline
\citet{lan_robust_2025} & 2025 & – & – & \checkmark & \checkmark & – & – & – & -- & – & – & \checkmark & – & – & – \\ \hline
\citet{li_cyber-resilient_2025}  & 2025 & – & – & \checkmark & \checkmark & \checkmark & – & – & – & \checkmark & \checkmark & – & – & – & – \\ \hline
\citet{li_hybrid_2025} & 2025 & – & – & \checkmark & \checkmark & \checkmark & – & \checkmark & \checkmark & – & – & – & – & – & – \\ \hline
\citet{liu_multi-agent_2025} & 2025 & – & \checkmark & – & – & \checkmark & – & \checkmark  & \checkmark & – & – & \checkmark & – & \checkmark & – \\ \hline

\citet{liu2025distribution}& 2025 & - & $\checkmark$ & -& $\checkmark$ & - & -& $\checkmark$ & $\checkmark$ & -- & -& $\checkmark$ & - & - & -\\ \hline

\citet{ma_coordinated_2025}  & 2025     & – & – & \checkmark & \checkmark & – & – & \checkmark  & – & – & – & – & \checkmark & – & \checkmark \\ \hline
\citet{singh2025resilient}
& 2025 & $\checkmark$ & - & -& - & $\checkmark$ & -& $\checkmark$ & - & - & $\checkmark$& $\checkmark$ & - & - & -\\ \hline

\citet{sun2025seismic}& 2025 & $\checkmark$ & - & -& - & $\checkmark$ & -& - & - & - & -& - & $\checkmark$ & - & -\\ \hline

\citet{sun2025two}& 2025 & - & $\checkmark$ & -& $\checkmark$ & - & -&  $\checkmark$ & - & - & -& $\checkmark$ & - & - & -\\ \hline

\citet{wen2025data}& 2025 & $\checkmark$ & - & -& $\checkmark$ & - & -
& - & - & - & -& - & $\checkmark$ & - & -\\ \hline

\citet{wu2025hybrid}& 2025 & $\checkmark$ & - & -& $\checkmark$ & $\checkmark$ & -  & $\checkmark$ & - & - & -& - & - & - & -\\ \hline

\citet{yang_shared_2025} & 2025 & \checkmark & – & –  & \checkmark & – & – & – & -- & – & – & \checkmark & – & \checkmark & – \\ \hline
\citet{zhang_exploring_2025}   & 2025   & \checkmark & – & – & – & \checkmark & – & – & – & – & – & – & – & – & – \\ \hline
\citet{zhao_enhancing_2025} & 2025 & \checkmark & – & – & \checkmark & \checkmark & - & \checkmark  & – & – & – & – & \checkmark & - & \checkmark \\ \hline
\citet{zhao_enhancing_2025-1} & 2025 & – & \checkmark & – & \checkmark & \checkmark & – & \checkmark  & – & – & – & – & \checkmark & – & \checkmark \\ \hline
\citet{zhao2025two}& 2025 & - & $\checkmark$ & -& $\checkmark$ & $\checkmark$ & -& $\checkmark$ & - & - & -& - & $\checkmark$ & - & -\\ \hline
\end{tabular}
\end{table}

\begin{table}[!h]
\ContinuedFloat
\centering
\scriptsize
\setlength{\tabcolsep}{3pt}
\caption[]{
continued}
\renewcommand{\arraystretch}{1}
\begin{tabular}{|l|c|c|c|c|c|c|c|c|c|c|c|c|c|c|c|}
\hline
\multicolumn{2}{|c|}{} & \multicolumn{3}{c|}{Uncertainty levels} & \multicolumn{3}{c|}{Coping strategies} & \multicolumn{4}{c|}{Endogenous disruptions} & \multicolumn{4}{c|}{Exogenous disruptions} \\\hline
\textbf{Article} & \textbf{Year} & \textbf{Mild} & \textbf{Moderate} & \textbf{Deep} &
\textbf{Robustness} & \textbf{Resilience} & \textbf{Antifragility} &
\textbf{OP} & \textbf{ORG} & \textbf{SC} & \textbf{SEC} & \textbf{ENV} & \textbf{NAT} & \textbf{SOC} & \textbf{INF} \\ \hline

\citet{appiah2026optimizing}& 2026 & $\checkmark$ & - & -& - & $\checkmark$ & -& -- & - & - & -& - & $\checkmark$ & - & -\\ \hline

\citet{chen2026kullback}& 2026 & $\checkmark$ & - & -& $\checkmark$ & - & -& $\checkmark$ & -- & -& -& $\checkmark$ & - & -& -\\ \hline

\citet{chen2026robust}& 2026 & - & $\checkmark$ & -& $\checkmark$ & - & -& $\checkmark$ & - & - & -& $\checkmark$ & - & - & -\\ \hline

\citet{dangelo2026design}& 2026 & $\checkmark$ & -- & --
& $\checkmark$ & - & -& $\checkmark$ & - & - & -& $\checkmark$ & - & - & -\\ \hline

\citet{faisal2026robust}& 2026 & - & $\checkmark$ & -& $\checkmark$ & - & -& - & - & - & -& - & - & - & -\\ \hline

\citet{fonseca2026resilience}& 2026 & - & $\checkmark$ & -& - & $\checkmark$ & -& -& -& -& $\checkmark$& - & $\checkmark$ & $\checkmark$ & $\checkmark$\\ \hline

\citet{hadi2026robust}& 2026 & - & $\checkmark$ & -& $\checkmark$ & - & -& $\checkmark$ & - & - & -& - & - & - & -\\ \hline

\citet{hajialigol2026hierarchical}& 2026 & - & $\checkmark$ & -
& - & $\checkmark$ & -& \checkmark  & - & -- & -& $\checkmark$ & $\checkmark$ & - & -\\ \hline

\citet{hashemizadeh2026optimal}& 2026 & $\checkmark$ & - & -& $\checkmark$ & - & -& - & - & - & -& -- & - & $\checkmark$ & -
\\ \hline

\citet{hassankashi2026flexible}& 2026 & -& $\checkmark$ & -
& $\checkmark$ & - & -& $\checkmark$ & - & - & -& $\checkmark$ & $\checkmark$ & $\checkmark$ & -\\ \hline

\citet{hosseinzadeh2026mixed}& 2026 & - & $\checkmark$ & -& $\checkmark$ & - & -& $\checkmark$ & - & - & -& $\checkmark$ & - & $\checkmark$ & -\\ \hline

\citet{javidsharifi2026resilience}& 2026 & - & $\checkmark$ & -
& - & $\checkmark$ & -& - & - & - & -& - & - & - & $\checkmark$\\ \hline

\citet{jia2026coordinated}& 2026 & -- & $\checkmark$ & -& $\checkmark$ & - & -& $\checkmark$ & - & - & -& $\checkmark$ & - & - & -
\\ \hline

\citet{jing2026resilience}& 2026 & - & $\checkmark$ & -& $\checkmark$ & $\checkmark$ & -& $\checkmark$ & - & - & -& - & - & - & -
\\ \hline

\citet{khosravi2026networked}& 2026 & - & $\checkmark$ & -& - & $\checkmark$ & -
& \checkmark  & -& - & $\checkmark$& -& - & - & -\\ \hline

\citet{laveneziana2026potential}& 2026 & - & $\checkmark$ & -
& $\checkmark$ & - & -& - & -& - & -& - & - & $\checkmark$ & -
\\ \hline

\citet{li2026climate}& 2026 & $\checkmark$ & - & -& -& $\checkmark$ & -
& \checkmark &- & - & -& - & $\checkmark$ & - & -\\ \hline

\citet{li2026mitigating} & 2026 & $\checkmark$ & - & -& - & $\checkmark$ & -& $\checkmark$ & - & -- & -& -- & - & - & -\\ \hline

\citet{olleik2026planning}& 2026 & $\checkmark$ &- & -& $\checkmark$ & - & -& - & - & - & -& -- & -- & $\checkmark$ & $\checkmark$\\ \hline

\citet{pradana2026unified}& 2026 & $\checkmark$ & - & -
& $\checkmark$ & -& -& $\checkmark$ & -& - & -& $\checkmark$ & - & -& -
\\ \hline

\citet{ren2026collaborative}& 2026 & $\checkmark$ & - & -& - & - & -
& $\checkmark$ & - & - & -& $\checkmark$ & - & $\checkmark$ & -\\ \hline

\citet{seyednouri2026distributed}& 2026 & - & $\checkmark$ & -& $\checkmark$ & - & -& - & $\checkmark$ & - & -& - & - & $\checkmark$ & -\\ \hline

\citet{tangi2026global}& 2026 & - & - & $\checkmark$& $\checkmark$ & $\checkmark$ & -& - & - & - & -& - & - & $\checkmark$ & -- \\ \hline

\citet{teng2026distributed}& 2026 & $\checkmark$ & -& -& - & $\checkmark$ & -& $\checkmark$ & - & - & -& $\checkmark$ & - & - & -
\\ \hline

\citet{wang2026behaviorally}& 2026 & $\checkmark$ & - & -& $\checkmark$ & $\checkmark$ & -& \checkmark & $\checkmark$ & - & -& $\checkmark$ & $\checkmark$ & - & -
\\ \hline

\citet{xie2026data}& 2026 & $\checkmark$ &- & -& $\checkmark$ & - & -
& $\checkmark$ & - & -& -& $\checkmark$ & -& $\checkmark$ & -\\ \hline

\citet{xu2026two} & 2026 & $\checkmark$ & - & -& $\checkmark$ & - & -& $\checkmark$ &- & - & -& $\checkmark$ & - & -- & -\\ \hline

\citet{yan2026enhanced}& 2026 & $\checkmark$ & -& -& $\checkmark$ & - & -& $\checkmark$ & - & - & -& $\checkmark$ & - & $\checkmark$ &-\\ \hline

\citet{yang2026methodology}& 2026 & $\checkmark$ & - & -& - & $\checkmark$ & -& $\checkmark$ & - & - & -&- & - & $\checkmark$ & -
\\ \hline

\citet{yaseen2026resilient}& 2026 & $\checkmark$ & - & -& $\checkmark$ & $\checkmark$ & -& -& -& - & $\checkmark$& - & $\checkmark$ & - & -\\ \hline

\citet{zheng2026information} & 2026 & - & $\checkmark$ & -& $\checkmark$ & - & -& \checkmark  & - & - & - & -- & - & - & -\\ \hline

\end{tabular}
\end{table}

\subsection{Claimed coping strategies}
\label{claimed_strategies}
We now turn to \hyperref[RQ2]{RQ2} and examine which coping strategies the reviewed studies claim, how these have changed over time, and how they relate to the disruption sources and uncertainty levels identified above. We group coping strategies into robustness, resilience, and antifragility (see Section~\ref{conceptual_framework}). Throughout this subsection, we count a strategy when a study claims it (Table~\ref{tab:merged disruptions, uncertainty, coping}); Sections~\ref{mapping_methods} and~\ref{claim_vs_reality} examine whether it is actually implemented.

\begin{figure}[!h]
\centering
\begin{tikzpicture}
\begin{axis}[
    ybar stacked,
    bar width=12pt,
    width=10cm,
    height=8cm,
    enlarge x limits=0.10,
    ymin=0,
    xlabel={Year},
    ylabel={Number of Papers},
    symbolic x coords={2007,2013,2014,2015,2017,2018,2019,2020,2021,2022,2023,2024,2025, 2026},
    xtick=data,
    xticklabel style={rotate=45, anchor=east,yshift=-5pt,xshift=3pt},
    nodes near coords,
    nodes near coords style={ black},
    every node near coord/.append style={anchor=center},
    legend style={at={(0.5,-0.20)}, anchor=north, legend columns=-1}
]

\addplot+[fill=orange] coordinates {
(2007,1) (2013,0) (2014,2) (2015,1) (2017,1) (2018,1) 
(2019,1) (2020,2) (2021,0) (2022,1) (2023,6) (2024,7) (2025,16)
(2026,21)};

\addplot+[fill=cyan] coordinates {
(2007,0) (2013,0) (2014,0) (2015,0) (2017,0) (2018,0)
(2019,1) (2020,2) (2021,1) (2022,2) (2023,6) (2024,6) (2025,16)
(2026,13)};

\addplot+[fill=teal] coordinates {
(2007,0) (2013,1) (2014,0) (2015,0) (2017,0) (2018,0)
(2019,0) (2020,0) (2021,0) (2022,0) (2023,3) (2024,1) (2025,0)
(2026,0)};

\legend{Robustness, Resilience, Antifragility}

\end{axis}
\end{tikzpicture}
\caption{Number of studies per year claiming robustness, resilience, or antifragility. Since 2023, resilience has been claimed about as often as robustness, whereas antifragility appears in only five reviewed studies. A study may claim more than one strategy. The 2026 bar covers studies published through June 2026.}
\label{fig:yearly trending}
\end{figure}
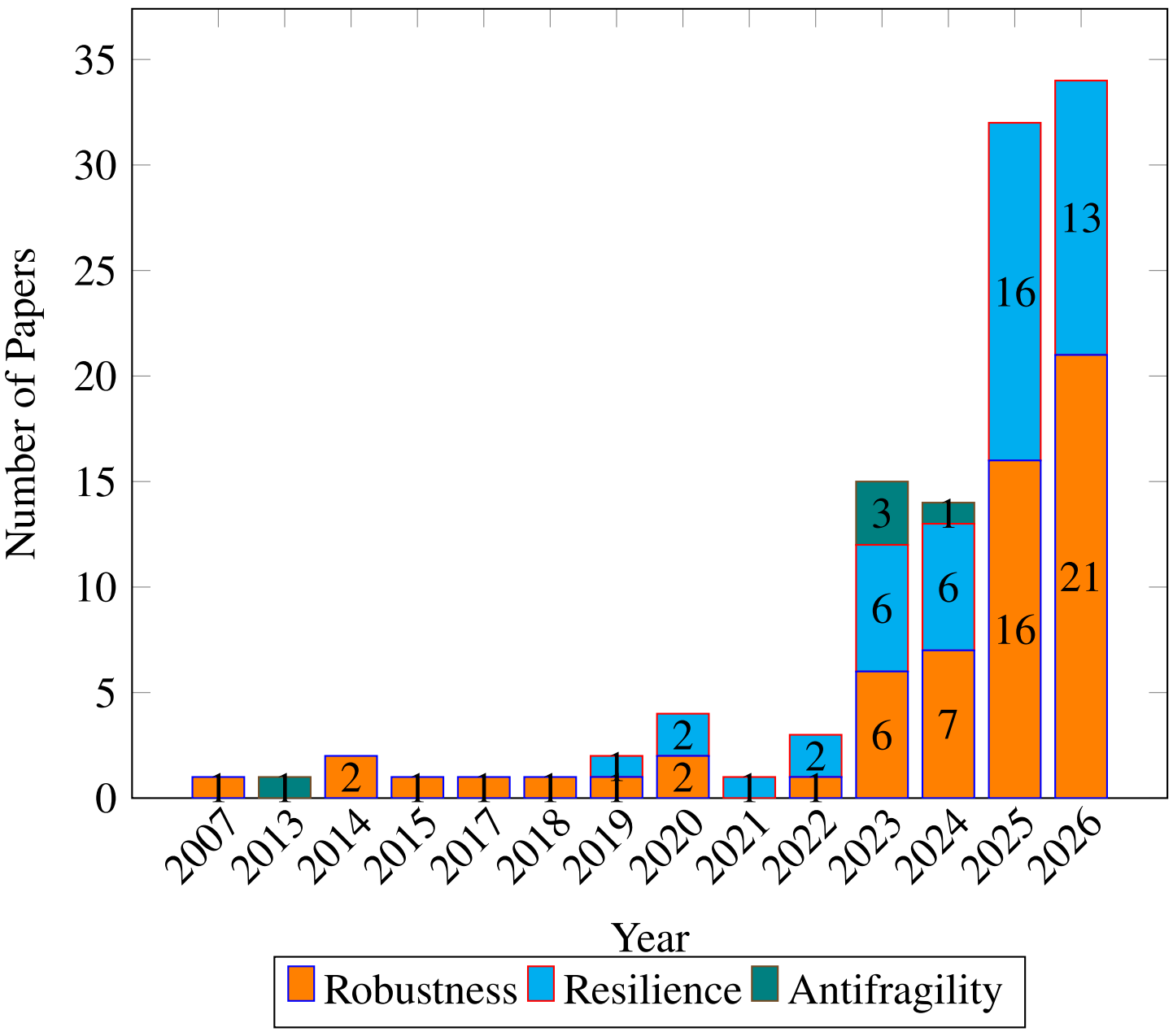

To examine whether the relative use of coping strategies has changed over time, Figure~\ref{fig:yearly trending} (derived from Table~\ref{tab:merged disruptions, uncertainty, coping}) shows the number of studies per coping strategy and year. Since the total number of reviewed studies grows noticeably over time, from one or two per year before 2020 to more than 30 in 2025, absolute counts largely reflect overall publication growth; we therefore compare years using each strategy's share of that year's coping-strategy studies. Note that 2026 includes only studies published through the end of June 2026.
Most reviewed studies focus on resisting and recovering from disruptions (robustness and resilience), whereas few address antifragility. Resilience first appears in the dataset in 2019 and, since 2023, accounts for a share comparable to robustness (e.g., 16 of 32 assignments in 2025). Antifragility remains underexplored: it first appears in 2013, following its introduction by \citet{taleb_mathematical_2013, taleb_antifragility_2013}, and appears in only six studies overall, with at most three in a single year (2023).
The number of studies addressing disruptions increases mainly from 2020 onward, and Table~\ref{tab:merged disruptions, uncertainty, coping} shows a similar increase in attention to higher levels of uncertainty. Several of these studies explicitly motivate their work with recent crises such as COVID-19 \citep{lotfi_antifragile_2023} or the variability of renewable-based systems \citep{coppitters_optimizing_2023}, although this review's design does not allow us to attribute the temporal pattern to these events.

\begin{figure}[!h]
\centering
\begin{tikzpicture}
\begin{axis}[
    ybar stacked,
    bar width=11pt,
    width=10cm,
    height=9cm,
    ylabel={Number of Articles},
    symbolic x coords={OP,ORG,SC,SEC,ENV,NAT,SOC,INF},
    xtick=data,
    ymin=0,
    ymax=58,
    enlarge x limits=0.12,
    legend style={at={(0.5,-.29)},anchor=north,legend columns=3},
   cycle list = {
        {fill=SkyBlue!85!black},
        {fill=BluishGreen!85!black},
        {fill=Vermillion!85!black},
    },
]

\addplot+[ybar stacked, nodes near coords, point meta=explicit symbolic]
coordinates {
    (OP, 30) [30]
    (ORG,11) [11]
    (SC,4)  [4]
    (SEC,6) [6]
    (ENV,32) [32]
    (NAT,13) [13]
    (SOC,21) [21]
    (INF,9) [9]
    };

\addplot+[ybar stacked, nodes near coords, point meta=explicit symbolic]
coordinates {
    (OP,25) [25]
    (ORG,8) [8]
    (SC,8) [8]
    (SEC,7) [7]
    (ENV,15) [15]
    (NAT,20) [20]
    (SOC,9) [9]
    (INF,13) [13]
};

\addplot+[ybar stacked, nodes near coords, point meta=explicit symbolic]
coordinates {
    (OP,1) [1]
    (ORG,2) [2]
    (SC,3) [3]
    (SEC,0) [0]
    (ENV,2) [2]
    (NAT,0) [0]
    (SOC,1) [1]
    (INF,0) [0]
};

\legend{Robustness, Resilience, Antifragility}
\path (axis cs:SEC,0) --
      coordinate[pos=0.5] (separator)
      (axis cs:ENV,0);
\end{axis}
\node[below] at (2,-0.5) {Endogenous};
\node[below] at (6,-0.5) {Exogenous};
\draw (separator) -- ++(0,-1cm);
\draw (0,0) -- (0,-1) -- (8.42,-1) -- (8.42,0);
\node[below] at (4,-1) {Disruption source};
\end{tikzpicture}
\caption{Stacked bar chart of coping strategies by disruption source (from left to right: internal operational (OP), organizational (ORG), supply-chain (SC), and security-related (SEC) disruptions as endogenous sources, and environmental (ENV), natural-disaster (NAT), socio-economic (SOC), and infrastructure-breakdown (INF) disruptions as exogenous sources; see Table~\ref{tab:taxonomy}). Each study is counted once for every combination of category and claimed coping strategy; studies that claim none of the three strategies are not shown.}
\label{fig:subdisruption_coping_strategies}
\end{figure}
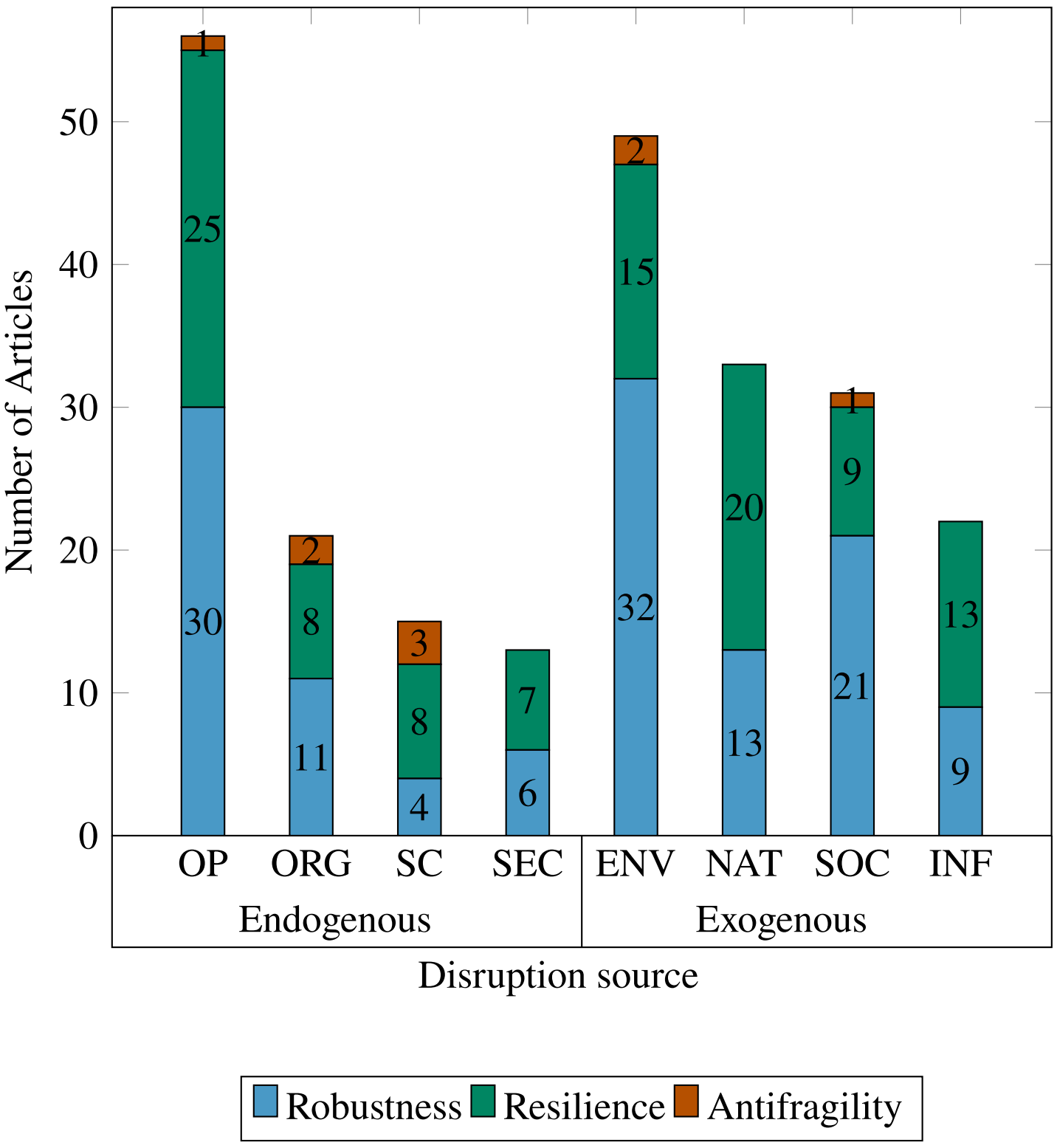

Figure~\ref{fig:subdisruption_coping_strategies} links disruption sources to the coping strategies the reviewed studies claim to adopt. At the study level (Table~\ref{tab:merged disruptions, uncertainty, coping}), robustness is the most frequently claimed strategy (59 of the 102 studies), followed by resilience (47 studies) and antifragility (5 studies); 18 studies claim both robustness and resilience, and 12 claim none of the three. Across disruption sources, robustness predominates for environmental variability (ENV: 32 versus 15 counts for resilience), internal operational disruptions (OP: 30 versus 25), socio-economic risks (SOC: 21 versus 9), and organizational disruptions (ORG: 11 versus 8), whereas resilience predominates for natural disasters (NAT: 20 versus 13), infrastructure breakdowns (INF: 13 versus 9), and supply-chain disruptions (SC: 8 versus 4), and is about as common as robustness for security-related disruptions (SEC: 7 versus 6).
This pattern is consistent with the distinction between background variability and discrete events introduced in Section~\ref{sec:disruption_sources_review}: ENV, which consists entirely of variability, is addressed mainly through robustness, whereas NAT, which consists entirely of discrete events, and INF, which consists predominantly of them, are addressed mainly through resilience. Antifragility remains marginal: its nine study--category counts come from only five studies, and it is absent for SEC, NAT, and INF.
Regarding \hyperref[RQ2]{RQ2}, the strategies claimed under deep uncertainty follow the same overall preference: of the 22 studies classified under deep uncertainty, 17 claim robustness, 7 resilience, and only 1 antifragility. Sections~\ref{mapping_methods} and ~\ref{claim_vs_reality} examine whether these claimed strategies are actually implemented.

\subsection{Mapping methods to coping strategies}
\label{mapping_methods}
The counts above reflect the strategies studies claim. To address \hyperref[RQ3]{RQ3}, we examine the mathematical methods the studies use, to assess what they actually do. We group these methods into \textbf{method families}: sets of methods that represent uncertainty the same way and select solutions using the same decision criterion, regardless of the solution algorithm or application. Table~\ref{tab:method_strategy_mapping} lists the method families identified in the reviewed studies, 
the coping strategy each family implements, and the role it plays in doing so.

{\small
\begin{longtable}{p{4.5cm} p{3.2cm} p{6.8cm}}
\caption{Method families identified in the reviewed studies, the coping strategy each implements
, and the role of the method in implementing it.}
\label{tab:method_strategy_mapping} \\
\hline
\textbf{Method family} & \textbf{Coping strategy implemented} & \textbf{Role of the method} \\
\hline
\endfirsthead
\hline
\textbf{Method family} & \textbf{Coping strategy implemented} & \textbf{Role of the method} \\
\hline
\endhead
\multicolumn{3}{l}{\textbf{Robustness}} \\ \hline
Worst-case robust optimization (min--max) & Robustness (worst-case) & Guaranteed feasibility under the worst scenario via buffers and redundancy, at the cost of conservative margins \\
Distributionally robust optimization (DRO, DRCC) & Robustness (worst-case over distributions) & Optimizes against the worst-case distribution in an ambiguity set (box-polyhedral, Wasserstein, Kullback--Leibler), reducing the pessimism of single worst-case designs \\
Adjustable robust optimization (ARO, min--max--min) & Robustness (worst-case, adjustable) & ``Here-and-now'' decisions plus ``wait-and-see'' recourse for the worst case; uncertainty budgets and adjustable conservatism \\
Information Gap Decision Theory (IGDT) & Robustness & Maximizes the tolerable radius of deviation from nominal conditions that still guarantees a satisfactory outcome \\
Multi-stage multi-scenario robust optimization & Robustness (flexible) & First-stage decisions robust across all considered scenarios, not optimized for the worst case alone\\
Two-stage stochastic and scenario-based optimization & Partial robustness (multi-scenario approximation) & Probability-weighted or representative scenarios with two-stage recourse and, in some cases, tail-risk measures \\
DMDU and scenario-satisficing & Robustness (flexible) & Satisfactory performance across many sampled futures without probability distributions; scenario discovery and stress testing\\
Possibilistic and fuzzy--grey programming & Robustness & Formal imprecision formalisms for imprecise parameters and sparse data \\
Reliability simulation (Markov processes, Monte Carlo) & Robustness (in decision analysis) & Evaluates supply reliability across sampled failure states outside the optimization model \\
\hline
\multicolumn{3}{l}{\textbf{Resilience}} \\ \hline
Restoration optimization (repair sequencing, reconfiguration, recovery dispatch) & Resilience & Time-indexed recovery decisions after a disruption; in the reviewed studies also combined with DRO or learning-based fault scenarios \\
Hardening + post-event dispatch; load-not-served minimization; storage, redundancy, and autonomy targets; RL-based control & Robustness under a resilience label, unless a recovery pathway is modeled & Protect performance in advance or during the disruption; commonly labeled resilience in the reviewed studies \\
Simulation, indices, and key performance indicators & Resilience (measured only) & Ex post quantification: recovery simulations, composite indices, capacity margins, and recovery-time metrics \\
\hline
\multicolumn{3}{l}{\textbf{Antifragility}} \\ \hline
Skewness-based antifragile design optimization (ADO) & Closest to antifragility & Prefers designs whose outcomes grow under increased input uncertainty\\
Robust/stochastic optimization with learning-effect coefficients & Antifragility (proxy) & Antifragility coefficients, experience-curve cost reductions, and blockchain/IoT adaptation as proxies; gains not linked to disruptions \\
System dynamics & Antifragility (conceptual) & Reinforcing loops capturing performance growth, without quantitative tests \\
\hline
\end{longtable}}

Two observations follow from Table~\ref{tab:method_strategy_mapping}. First, the pairings between methods and strategies are strongly asymmetric: robustness is served by a broad set of optimization formalisms (worst-case RO, DRO, ARO, IGDT, and DMDU), whereas resilience methods split between recovery mechanisms within the optimization model (restoration optimization) 
and ex post quantification (indices, simulation, performance targets), and antifragility is operationalized formally only by the skewness-based antifragile design optimization (ADO) of \citet{coppitters_optimizing_2023}. 
Second, several method families cross strategy boundaries. DRO is a robustness formalism but appears in several studies pursuing resilience objectives, and two-stage hardening frameworks are labeled robustness or resilience depending on whether the post-event recourse is treated as a worst-case contingency or a recovery target. The method family alone therefore does not determine which coping strategy a study implements; Section~\ref{claim_vs_reality} therefore classifies each study individually.

\subsection{Claimed versus implemented coping strategies}
\label{claim_vs_reality}
Across the reviewed literature, researchers often use the terms ``robust'' and ``resilient'' interchangeably, and some studies claim a coping strategy more strongly than their models support. We now turn to the second part of \hyperref[RQ3]{RQ3}, i.e., how studies have verified that their solutions are robust, resilient, or antifragile. Starting from the strategies each study claims (Table~\ref{tab:merged disruptions, uncertainty, coping}), we use our operational definitions in Section~\ref{conceptual_framework} to classify each study by where its claimed strategy is implemented: \textbf{in the formulation} (as an objective, constraint, or decision mechanism that shapes the selected solution), \textbf{measured only ex post} (as an index, simulation, or sensitivity analysis), or \textbf{only as a label}, without a corresponding mechanism. 
In particular, we classify resilience as implemented only when the model represents a post-disruption recovery pathway, i.e.\ time-indexed performance restored through recourse decisions; we classify formulations that protect performance in advance through buffers, redundancy, or scenario-wide robust or distributionally robust protection as implemented robustness. The classification locates where a concept is treated, not whether the treatment is valuable: ex post assessment remains a meaningful and common practice. 
Per-study classifications are provided in Tables~\ref{tab:claim_reality_robustness} and~\ref{tab:claim_reality_resilience} in Appendix~\ref{Appendix}; figure~\ref{fig:method_uncertainty} summarizes them by uncertainty level, and Table~\ref{tab:claim_reality_antifragility} covers antifragility.

For \textbf{robustness}, the claim--implementation gap is narrow (see Table~\ref{tab:claim_reality_robustness} in Appendix~\ref{Appendix} and Figure~\ref{fig:method_uncertainty}a). Nearly all studies that claim robustness implement it: worst-case robustness through classical robust optimization, DRO, ARO, and IGDT in the formulation, and flexible robustness through DMDU, scenario-satisficing, and formal imprecision (possibilistic and fuzzy--grey programming), either in the formulation or, for DMDU studies and one reliability-simulation study, in the decision analysis. Multi-scenario approximations consider several future scenarios rather than a single worst case, but do not achieve full multi-scenario robustness in the sense of \citet{shavazipour2026ms2mop} (i.e., optimizing solutions for all scenarios simultaneously). Only two studies claim robustness without a corresponding mechanism: a literature- and expert-based methodological assessment \citep{sharmina_envisioning_2019} and a forecasting-based energy management study \citep{singh_machine_2024}.

For \textbf{resilience}, the gap is wider (see Table~\ref{tab:claim_reality_resilience}). Applying the recovery-pathway criterion, only seven studies implement resilience in the formulation: three use restoration optimization, and four combine load-shedding, distributionally robust, or storage-based designs with a modeled recovery pathway. Twenty-two studies, including hardening-plus-dispatch and learning-based control studies, protect performance through redundancy, storage and autonomy targets, load-not-served minimization across outage scenarios, or (distributionally) robust control without modeling recovery; these implement robustness under a resilience label (e.g., \citet{li_cyber-resilient_2025}). Twelve studies quantify resilience only ex post, through indices, simulation, or key performance indicators (e.g., \citet{rachunok_sensitivity_2020, kumar_optimizing_2025, li2026climate}), and six use the term without a corresponding mechanism. Resilience is therefore claimed far more often than it is implemented: most studies with a resilience mechanism protect performance in advance rather than modeling recovery. Studies that explicitly combine both strategies, protecting against uncertainty with robust methods while restoring critical loads through recovery decisions (e.g., \citet{oskouei_multi-stage_2023}), correspond to the robust--resilient core of Figure~\ref{fig:strategy_selection}.

For \textbf{antifragility}, an emerging concept (Figure~\ref{fig:yearly trending}), the gap is sharpest (Table~\ref{tab:claim_reality_antifragility}). All reviewed antifragility studies adopt Taleb's notion of gaining from disorder \citep{taleb_things_2012}, but only \citet{coppitters_optimizing_2023} come closest; the remaining studies either rely on proxy indicators whose gains are not linked to disruptions or remain conceptual. Overall, the gap between claimed and implemented coping strategies widens from robustness to resilience to antifragility, indicating that future work should focus on implementing resilience and antifragility in model formulations (\hyperref[RQ4]{RQ4}).

\begin{table}[!h]
\centering
\small
\caption{Claimed versus demonstrated antifragility 
(5 studies).}
\label{tab:claim_reality_antifragility}
\begin{tabular}{p{3cm} p{5.5cm} p{5.6cm} 
}
\hline
\textbf{Study} & \textbf{Claimed mechanism} & \textbf{Evidence reported}\\
\hline
\citet{coppitters_optimizing_2023} & Skewness-optimized design (ADO) & Under doubled input uncertainty, the favorable tail improves while a fragile design is harmed\\
\citet{johnson_antifragility_2013} & System dynamics (conceptual) & Reinforcing loop capturing performance growth; no quantitative test \\
\citet{lotfi_antifragile_2023, lotfi_antifragile_2023-1, lotfi_data-driven_2024} & Robust optimization with antifragility and resilience constraints; learning-rate, experience-curve, and blockchain proxies & Small cost reduction for higher antifragility coefficients; learning-driven gains not linked to disruptions\\
\hline
\end{tabular}
\end{table}

Figure~\ref{fig:method_uncertainty} (based on Tables~\ref{tab:claim_reality_robustness} and~\ref{tab:claim_reality_resilience} in Appendix~\ref{Appendix} and the uncertainty levels in Table~\ref{tab:merged disruptions, uncertainty, coping}) relates these classifications to the level of uncertainty. In panel (a), three method families align with theoretical expectations. Multi-scenario approximations appear only under mild and moderate uncertainty, since scenario trees and two-stage stochastic formulations require futures that can be enumerated and weighted. ARO concentrates on deep uncertainty (7 of 12), consistent with uncertainty budgets that require no distributional assumptions. DMDU and scenario-satisficing span all three levels, with half of the studies under deep uncertainty, and are the only family that addresses deep uncertainty through exploratory modeling over sampled futures rather than optimization against a worst case (e.g., \citep{tangi2026global, baker_robust_2025, baker_finding_2017}). DRO departs from expectation: although motivated by unknown distributions, 11 of the 16 DRO studies operate under mild uncertainty and only two under deep uncertainty \citep{li_cyber-resilient_2025, li_hybrid_2025}. This suggests that ambiguity sets typically rely on well-characterized data, so DRO covers sampling error rather than distributional disagreement. In panel (b), resilience implemented in the formulation is rare (7 studies: three under mild, two under moderate, and two under deep uncertainty), whereas resilience implemented as robustness is the largest group (22 studies) and spans all three levels. Measured-only studies concentrate under mild uncertainty (10 of 12), and the six label-only studies span all three levels.

\begin{figure*}[!h]
\centering
\resizebox{\textwidth}{!}{%
\begin{tikzpicture}

\begin{axis}[
    name=robustness,
    width=11cm,
    height=9cm,
    xbar stacked,
    bar width=12pt,
    xmin=0,
    xmax=19.4,
    xtick={0,2.5,5,7.5,10,12.5,15,17.5},
    xlabel={Number of studies},
    xlabel style={font=\large},
    tick label style={font=\large},
    yticklabel style={
        font=\large,
        text width=5cm,
        align=right
    },
    symbolic y coords={
        Worst-case RO,
        DRO,
        ARO,
        IGDT,
        Multi-scenario approx.,
        DMDU / satisficing,
        Possibilistic / fuzzy-grey,
        Reliability simulation,
        Label only
    },
    ytick=data,
    y dir=reverse,
    enlarge y limits=0.07,
    xmajorgrids=true,
    grid style={gray!25},
    axis x line*=bottom,
    axis y line*=left,
    axis line style={black,thick},
    tick style={black,thick},
    clip=false,
    title={\textbf{(a) Robustness: method family}},
    title style={
        font=\Large,
        at={(0,1.04)},
        anchor=south west
    },
    point meta=x,
    point meta=rawx,
    nodes near coords={%
        \pgfmathfloattoint{\pgfplotspointmeta}%
        \let\barvalue\pgfmathresult
        \ifnum\barvalue=0\relax
        \else
            \barvalue
        \fi
    },
    every node near coord/.append style={
        font=\large\bfseries
    },
    legend style={
        at={(0.76,0.02)},
        anchor=south west,
        draw=none,
        font=\large,
        row sep=2pt
    },
    legend cell align={left}
]

\addplot+[
    fill=mildblue,
    draw=white,
    line width=0.7pt
] coordinates {
    (3,{Worst-case RO})
    (11,{DRO})
    (1,{ARO})
    (0,{IGDT})
    (2,{Multi-scenario approx.})
    (2,{DMDU / satisficing})
    (0,{Possibilistic / fuzzy-grey})
    (1,{Reliability simulation})
    (0,{Label only})
};

\addplot+[
    fill=moderateblue,
    draw=white,
    line width=0.7pt
] coordinates {
    (3,{Worst-case RO})
    (3,{DRO})
    (4,{ARO})
    (3,{IGDT})
    (4,{Multi-scenario approx.})
    (2,{DMDU / satisficing})
    (2,{Possibilistic / fuzzy-grey})
    (0,{Reliability simulation})
    (1,{Label only})
};

\addplot+[
    fill=deepblue,
    draw=white,
    line width=0.7pt,
    every node near coord/.append style={text=white}
] coordinates {
    (3,{Worst-case RO})
    (2,{DRO})
    (7,{ARO})
    (0,{IGDT})
    (0,{Multi-scenario approx.})
    (4,{DMDU / satisficing})
    (0,{Possibilistic / fuzzy-grey})
    (0,{Reliability simulation})
    (1,{Label only})
};

\legend{Mild,Moderate,Deep}

\node[anchor=west,font=\large,text=gray!70!black]
    at (axis cs:9.3,{Worst-case RO}) {$n=9$};
\node[anchor=west,font=\large,text=gray!70!black]
    at (axis cs:16.3,{DRO}) {$n=16$};
\node[anchor=west,font=\large,text=gray!70!black]
    at (axis cs:12.3,{ARO}) {$n=12$};
\node[anchor=west,font=\large,text=gray!70!black]
    at (axis cs:3.3,{IGDT}) {$n=3$};
\node[anchor=west,font=\large,text=gray!70!black]
    at (axis cs:6.3,{Multi-scenario approx.}) {$n=6$};
\node[anchor=west,font=\large,text=gray!70!black]
    at (axis cs:8.3,{DMDU / satisficing}) {$n=8$};
\node[anchor=west,font=\large,text=gray!70!black]
    at (axis cs:2.3,{Possibilistic / fuzzy-grey}) {$n=2$};
\node[anchor=west,font=\large,text=gray!70!black]
    at (axis cs:1.3,{Reliability simulation}) {$n=1$};
\node[anchor=west,font=\large,text=gray!70!black]
    at (axis cs:2.3,{Label only}) {$n=2$};

\end{axis}

\begin{axis}[
    symbolic y coords={In formulation,As robustness,Measured only,Label only},
    at={(robustness.east)},
    anchor=west,
    xshift=6.4cm,
    width=7.6cm,
    height=9cm,
    xbar stacked,
    bar width=17pt,
    xmin=0,
    xmax=24,
    xtick={0,5,10,15,20,25},
    xlabel={Number of studies},
    xlabel style={font=\large},
    tick label style={font=\large},
    yticklabel style={
        font=\large,
        text width=5cm,
        align=right
    },
    ytick=data,
    y dir=reverse,
    enlarge y limits=0.12,
    xmajorgrids=true,
    grid style={gray!25},
    axis x line*=bottom,
    axis y line*=left,
    axis line style={black,thick},
    tick style={black,thick},
    clip=false,
    title={\textbf{(b) Resilience: implementation level}},
    title style={
        font=\Large,
        at={(0,1.04)},
        anchor=south west
    },
    point meta=rawx,
    nodes near coords={%
        \pgfmathfloattoint{\pgfplotspointmeta}%
        \let\barvalue\pgfmathresult
        \ifnum\barvalue=0\relax
        \else
            \barvalue
        \fi
    },
    every node near coord/.append style={
        font=\large\bfseries
    }
]

\addplot+[
    fill=mildblue,
    draw=white,
    line width=0.7pt
] coordinates {
    (3,{In formulation})
    (9,{As robustness})
    (10,{Measured only})
    (2,{Label only})
};

\addplot+[
    fill=moderateblue,
    draw=white,
    line width=0.7pt
] coordinates {
    (2,{In formulation})
    (9,{As robustness})
    (2,{Measured only})
    (3,{Label only})
};

\addplot+[
    fill=deepblue,
    draw=white,
    line width=0.7pt,
    every node near coord/.append style={text=white}
] coordinates {
    (2,{In formulation})
    (4,{As robustness})
    (0,{Measured only})
    (1,{Label only})
};

\node[anchor=west,font=\large,text=gray!70!black]
    at (axis cs:7.3,{In formulation}) {$n=7$};
\node[anchor=west,font=\large,text=gray!70!black]
    at (axis cs:22.3,{As robustness}) {$n=22$};
\node[anchor=west,font=\large,text=gray!70!black]
    at (axis cs:12.3,{Measured only}) {$n=12$};
\node[anchor=west,font=\large,text=gray!70!black]
    at (axis cs:6.3,{Label only}) {$n=6$};

\end{axis}

\end{tikzpicture}%
}

\caption{Distribution of reviewed studies across robustness method families and resilience implementation levels, classified by uncertainty level. }
\label{fig:method_uncertainty}
\end{figure*}
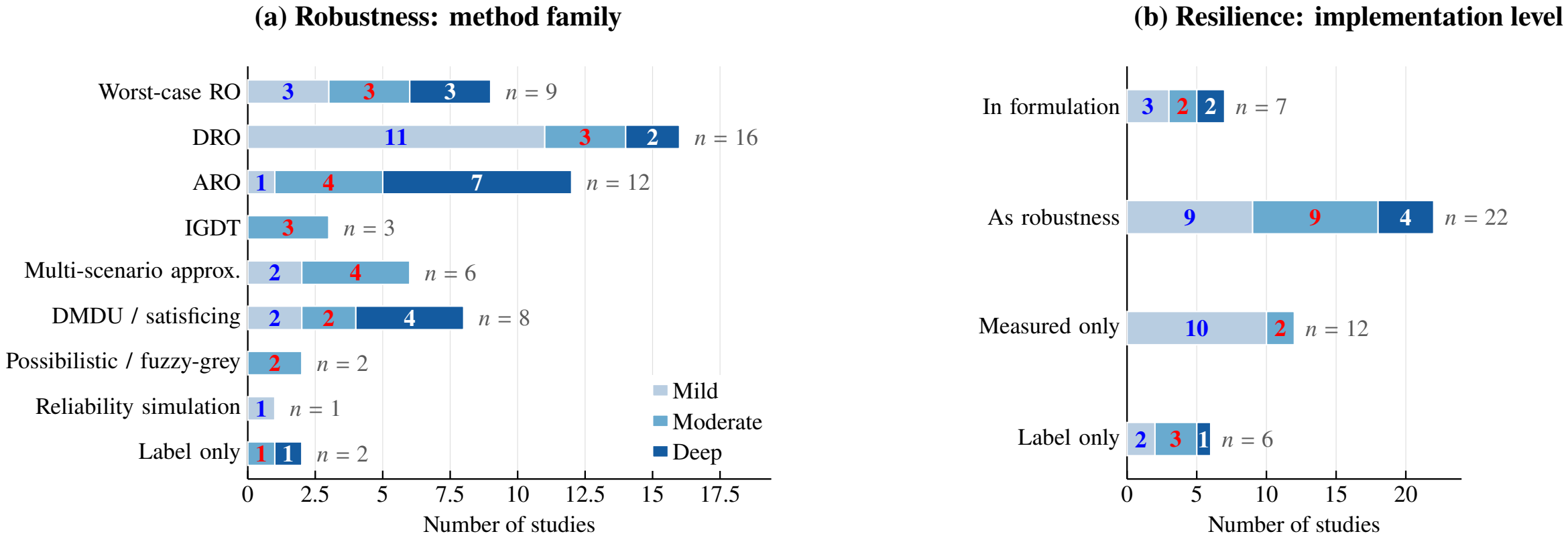

\section{Discussion}\label{Discussion}
In this section, building on the review and results presented in Sections~\ref{review of coping strategies} and \ref{Results and Synthesis}, including the answers to \hyperref[RQ1]{RQ1}--\hyperref[RQ3]{RQ3}, we interpret which coping strategies and solution approaches are appropriate for optimization-based decision support in energy systems under uncertainty, particularly deep uncertainty. The discussion first examines uncertainty more broadly, including its effects on the decision-making framework and its connection to DMDU. To clarify these relationships, we propose a decision flowchart that links different levels of uncertainty to corresponding coping strategies. 
We then provide guidelines for selecting an appropriate coping strategy based on problem characteristics, the nature and level of uncertainty, and decision-maker preferences. 

\subsection{Proposed guidelines}
Uncertainty is often not taken seriously until it materializes \citep{kalra_agreeing_2014, shavazipour_multi-objective_2021}; recent geological issues, energy supply disruptions, and climate change effects such as droughts, floods, hurricanes, and wildfires show the cost of underestimating it. Exogenous and endogenous disruptions also reinforce one another: dependence on foreign oil (exogenous) threatens supply continuity (endogenous) \citep{bustamante_challenges_2014}, while financial fragility within a network (e.g., cascading bankruptcies) can trigger macroeconomic instability (e.g., regional unemployment). Because confidence in predictions declines as uncertainty grows \citep{marchau_decision_2019}, practitioners need guidance on which approach suits which level of uncertainty.

\begin{figure}[!h]
  \centering
  \includegraphics[width=1\linewidth]{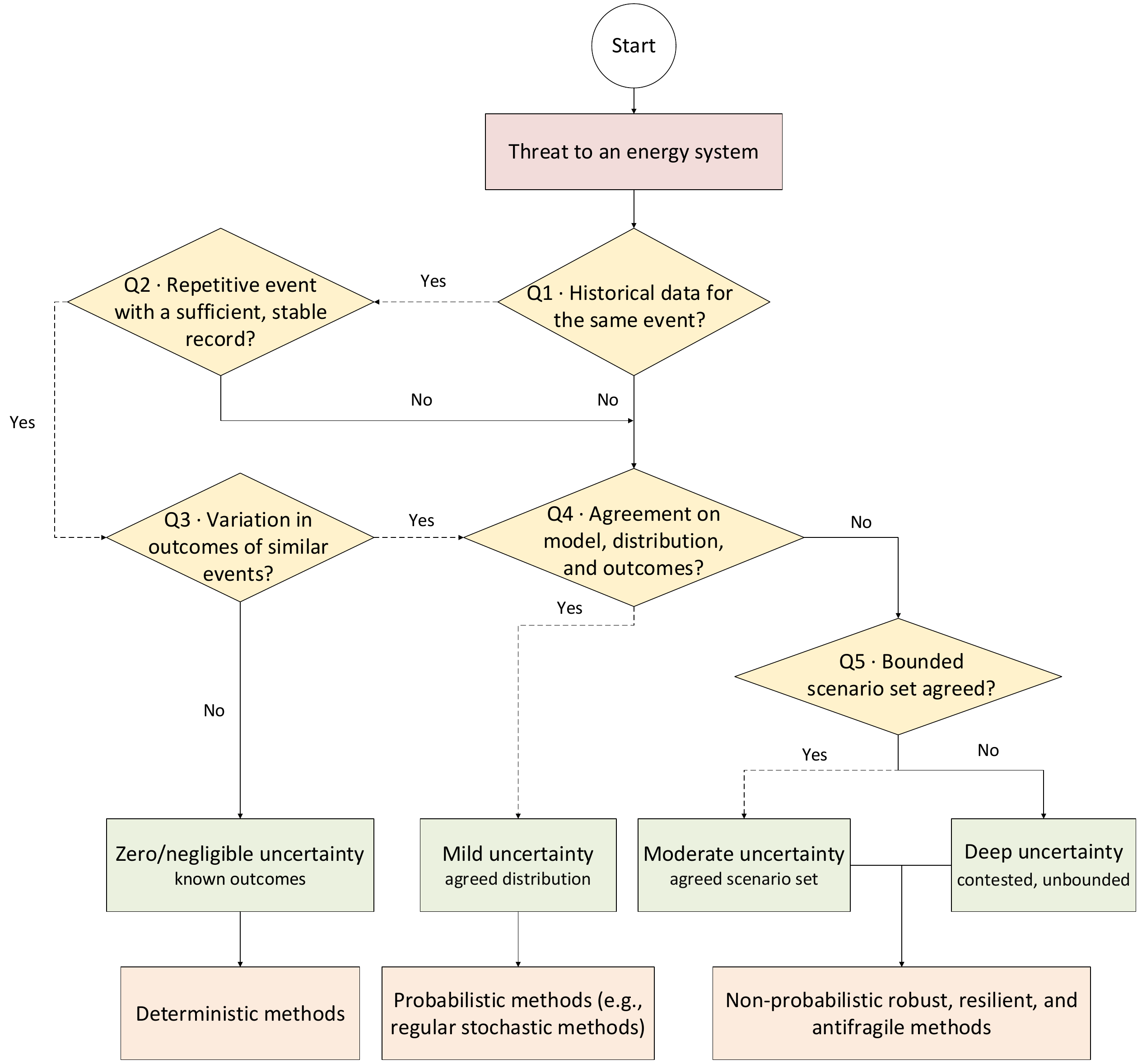}
  \caption{Decision flowchart assigning a threat to an uncertainty level and corresponding coping strategies. Dashed arrows: yes; solid arrows: no. Node labels Q1--Q5 correspond to Table~\ref{tab:nodes}.}
  \label{fig:Big picture}
\end{figure}

Drawing on Section~\ref{review of coping strategies}, the flowchart in Figure~\ref{fig:Big picture} takes an identified threat to an energy system as input. Through five binary decision nodes, it assigns the threat to one of four uncertainty levels and links each level to the suited methods: deterministic methods for negligible uncertainty, probabilistic methods for mild uncertainty, and non-probabilistic robust, resilient, and antifragile methods for moderate and deep uncertainty.
The levels build on \citet{walker_defining_2003}, \citet{kwakkel2010classifying}, and \citet{shavazipour_multi-objective_2021} and are consistent with the DMDU definition of deep uncertainty \citep{lempert_shaping_2003, marchau_decision_2019}. 
For moderate and deep uncertainty, the flowchart ends in a single box; the next Section discusses how to choose among robustness, resilience, and antifragility within it.
Table~\ref{tab:nodes} gives the operational test behind each node, and Table~\ref{tab:levels} summarizes the resulting levels and recommended methods. Note that what separates deep from moderate uncertainty is epistemic disagreement, not the number of scenarios.

\begin{table}[!h]
\centering\small
\caption{Decision nodes of Figure~\ref{fig:Big picture} and their operational tests.}
\label{tab:nodes}
\begin{tabularx}{\textwidth}{@{}c p{0.3\textwidth} X@{}}
\toprule
\# & Decision node & Operational test (answerable from available evidence) \\
\midrule
Q1 & Relevant historical data for the same event? & Do outage records or failure statistics exist for the components in the system under study or in comparable systems? \\
Q2 & Repetitive event with sufficient information? & Is the sample large enough to estimate the outcome distribution at acceptable confidence, and is the process approximately stationary (no structural change from environmental or socio-economic drivers)? \\
Q3 & Variation in historical data for similar events? & Are outcomes (near-)invariant across recorded occurrences? If so, consequences are treated as known and residual sampling or measurement error as negligible. \\
Q4 & Agreement on one model, distribution, and outcomes? & Can all parties accept a single system model, probabilities for future states, and a valuation of outcomes? This is the risk/uncertainty boundary of \citet{knight1964risk}. \\
Q5 & Can a bounded scenario set be agreed? & Without agreed probabilities, can the parties enumerate and agree on a finite scenario set that covers the plausible futures? \\
\bottomrule
\end{tabularx}
\end{table}

\begin{table}[!h]
\centering\small
\caption{Uncertainty levels and recommended coping strategies.}
\label{tab:levels}
\begin{tabularx}{\textwidth}{@{}p{0.14\textwidth} X p{0.17\textwidth} X@{}}
\toprule
Level & Defining condition & Method family & Examples \\
\midrule
Zero / negligible & Sufficient, stable record with invariant outcomes & Deterministic & Deterministic (multi-objective) optimization \\
Mild & Probabilities of future states can be estimated and agreed & Probabilistic & Stochastic programming, chance-constrained optimization (optimal for the expected future) \\
Moderate & No agreed distribution, but an agreed, bounded scenario set (a handful to a few tens) & Non-probabilistic, scenario-based & Scenarios embedded directly in the optimization model \\
Deep & Model, scenario space, and/or outcome valuation contested or unbounded & Non-probabilistic robust, resilient, antifragile & Stress-testing across thousands to millions of sampled futures \citep{Lempert2006, shavazipour_multi-objective_2021}; adaptive restoration pathways \citep{haas_dealing_2023} \\
\bottomrule
\end{tabularx}
\end{table}

\subsection{The continuum of coping strategies}
\begin{figure}[!h]
  \centering
  \includegraphics[width=0.95\linewidth]{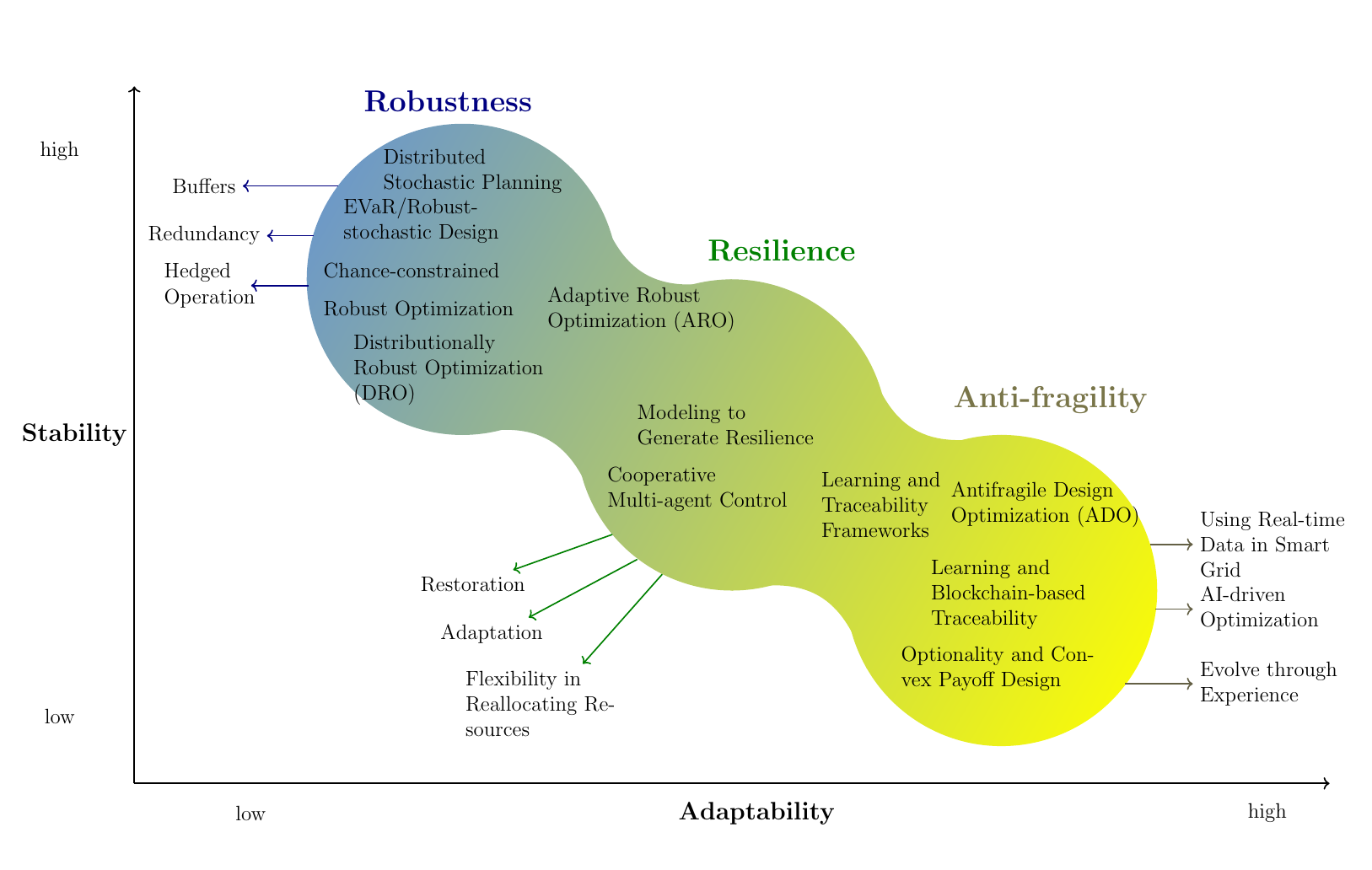}
  \caption{Comparative classification; it illustrates the continuum connections between robustness, resilience, and antifragility in the context of energy system optimization. The solution approaches are classified within this continuum based on the results in Section~\ref{Results and Synthesis}}
  \label{fig:Paradigm_shift1}
\end{figure}

The guideline in Figure~\ref{fig:Big picture} terminates, for moderate and deep uncertainty, in a single box: non-probabilistic robust, resilient, and antifragile methods. This subsection opens that box. Building on the mapping of the method families to coping strategies (Table~\ref{tab:method_strategy_mapping}; \hyperref[RQ3]{RQ3}), Figure~\ref{fig:Paradigm_shift1} guides the use of each coping strategy under specific conditions. 
Figure~\ref{fig:Paradigm_shift1} is organized along two axes that emerged from our synthesis as the selective criteria between coping strategies: (1) \textbf{stability}, i.e., resistance to failure when facing disruptions, which maintains acceptable performance during a disruption, and (2) \textbf{adaptability}, i.e., the capacity to change and adjust the structure and/or function in response to disruptions. The three strategies occupy overlapping regions along this continuum rather than separate categories. 

\textbf{Robustness: high stability, low adaptability.} The upper-left region of Figure~\ref{fig:Paradigm_shift1} contains methods that fix all decisions before uncertainty is revealed and guarantee performance across a prescribed uncertainty set, also known as \emph{static robustness}. 
These are typically one-stage formulations:\ protection is paid for in advance through buffers, redundancy, and hedged operation, making them the most conservative choice when any constraint violation is catastrophic (e.g., containment integrity in nuclear plants or structural safety of critical infrastructure).

\textbf{Resilience: trading stability for recovery.} 
Moving right, ARO marks the transition by splitting decisions into ``here-and-now'' and adjustable recourse variables, also called \emph{dynamic robustness}. To reduce the conservatism of static robust decision-making, it introduces the first growth of adaptability while maintaining worst-case guarantees (usually less costly than regular robustness), which is why it sits between the robustness and resilience regions. 
A resilience-oriented strategy lets the system perform somewhat worse than its regular or current performance, without failing, for a limited period after a disruption, rather than paying for all protective measures in advance. Resources for recovery are organized only under the realized disruption scenarios (e.g., load shedding of non-critical demand and backup dispatch during a microgrid fault, followed by reconfiguration)~\citep{gittell2006relationships, sheffi_resilient_2007}. This deferral makes resilience structurally less conservative than static robustness, but it requires a functioning recovery mechanism and thus a two- or multi-stage decision structure, in which first-stage decisions (e.g., capacity investment) are fixed before the disruption and later-stage decisions (e.g., dispatch, repair, or reconfiguration) adapt to the realized scenario~\citep{shavazipour2026ms2mop}.

A working \textbf{definition of antifragility for energy systems}.
Unlike robustness and resilience, antifragility has no widely accepted definition in the energy systems literature. Only one reviewed study tests whether the reported gains result from the disruption itself \citep{coppitters_optimizing_2023}, separating antifragility from adaptive resilience. Because consistent research and reproducible assessment require a common definition, we first state the definition used in this study, building on \citet{taleb_antifragile_2012} and \citet{taleb_mathematical_2013}, and then compare it with how the reviewed studies assess antifragility.

\citet{taleb_antifragile_2012} defines (anti)fragility by how a system reacts to stress: a fragile system suffers more harm as stress becomes stronger; a robust/resilient system is largely insensitive to it; and an antifragile system gains from it, up to a point. 
\citet{taleb_mathematical_2013} define fragility through the sensitivity of losses to increasing variability, while antifragility requires limited downside exposure and the ability to benefit from increasing variability. Two features of this definition matter for energy systems. First, fragility and antifragility can be assessed by examining how a given system responds to increasing stress, without comparing it to another system.

We translate this into energy-system terms as follows. A \textbf{disruption} is a deviation of an uncertain factor (a stressor, e.g., an electricity price, fuel supply, heat demand, or unit availability) from its expected value (in magnitude, duration, or frequency) that degrades the performance of designs not prepared for it, typically including the design that is optimal under the baseline scenario. The \textbf{baseline scenario} describes the conditions the system is planned for in the absence of disruptions (e.g., forecast prices, normal-year demand, and full unit availability); it is often the scenario in which the deterministic problem is solved, or the one that returns the expected performance value. A deviation that improves all feasible designs by similar amounts is a favorable shift, not a disruption. Each design is evaluated under the baseline scenario and increasingly severe disruptions, up to the worst disruption considered. A design \textbf{fails} if it becomes infeasible or its performance falls below a failure threshold set by hard requirements (e.g., meeting heat demand) or the decision-maker's tolerance (e.g., a budget limit). A gain is \textbf{significant} if it exceeds the modeling tolerance and is meaningful to the decision-maker. With respect to a given disruption, a design is:
\begin{itemize}
\item[(i)] \textbf{fragile} if it fails at some intensity of the disruption within the considered range;
\item[(ii)] \textbf{robust or resilient} if it does not fail at any intensity within the considered range. The two differ in how failure is avoided: a robust design withstands the disruption, whereas a resilient design degrades temporarily and recovers within a stated time, sometimes to a slightly better level than before;
\item[(iii)] \textbf{antifragile} if it not only survives the disruption (robust or resilient), but also performs significantly better under/after the disruption than in the baseline scenario. This aligns with Taleb's convexity in the response to a disruption/shock.
\end{itemize}

When disruptions are given as discrete scenarios rather than graded intensities, the same applies: an antifragile design must not fail in the baseline scenario or in any disruption scenario, and must perform significantly better in at least one disruption scenario.

Taleb's convexity requirement is defined for a single type of disruption whose intensity varies \citep{taleb_antifragile_2012, taleb_mathematical_2013}; for example, a higher price level, or more or longer price spikes, leads to higher benefits, assuming all production is sold. Different types of disruption, such as a fuel-price shock, a long cold period, and a unit outage, need their own intensity scales and are assessed separately; a design may respond convexly to one and concavely to another. Convexity has two practical consequences. A large disruption benefits the design more than several smaller ones with the same total intensity, and increasing the stressor's variability raises the design's average performance; \citet{coppitters_optimizing_2023} studied the latter by widening the ranges of uncertain parameters up to a reasonable bound. Convexity can also be detected without any comparison design: if the design's average performance under a slightly stronger and a slightly weaker version of the disruption exceeds its performance at the original intensity, the design gains from the stressor's variation itself \citep{taleb_mathematical_2013}. However, to count it as antifragility, performance must improve significantly after some variation in a disruption. 
In addition, for an antifragile design against multiple disruptions, it must not be concave in response to any disruption and must be convex in response to at least one disruption \citep{shavazipour2025HYDRA}.

For example, consider a design with a combined heat and power (CHP) unit and thermal storage that meets heat demand at every level of an electricity price spike. Below a certain price level, selling electricity is not worthwhile, and the design performs as in the baseline scenario; above that level, its gain grows with the price. Its response is therefore convex: one large spike benefits it more than two smaller spikes of the same total intensity, which may both stay below that level. Adaptation alone does not guarantee such a gain, since a design may adjust its operation only to avoid failure and still perform worse than in the baseline scenario. Most reviewed studies consider a few discrete scenarios rather than graded intensities, so the convexity test is rarely possible; we therefore use form (iii) as the defining test. 
In this study, we assess antifragility with respect to one disruption and one performance criterion at a time; what antifragility means, and how to measure it, across multiple disruptions and conflicting criteria remains an open question for future research (\hyperref[RQ4]{RQ4}). We do not claim this as a final definition, since the field has not yet reached agreement; instead, we propose it as a working reference that can be refined as more applications emerge. Table~\ref{tab:coping_tests} summarizes what each coping strategy requires and how to verify a claim about it.

\begin{table*}[!h]
\centering
\caption{Operational requirements and verification tests for the three coping strategies. A claim is supported only if the corresponding column reports evidence.}
\label{tab:coping_tests}
\footnotesize
\renewcommand{\arraystretch}{1}
\begin{tabularx}{\textwidth}{@{}>{\raggedright\arraybackslash\bfseries}p{2cm}*{6}{>{\raggedright\arraybackslash}X}@{}}
\toprule
 & Robustness & Resilience & Antifragility \\
\midrule
Minimum model structure & One-stage; adaptive and multi-stage formulations are also possible & Two- or multi-stage with recourse & Option activated by adverse conditions: passive (one-stage) or realized through recourse or an adaptive policy \\
Verification test & Does the design meet feasibility and optimality requirements in each considered scenario, according to the chosen robustness metric? & Does the performance trajectory recover within a stated time to an acceptable level (possibly slightly above the pre-disruption level), with bounded loss, in each considered scenario? & Does the design avoid failure in every considered scenario and perform significantly better under a disruption than in the baseline scenario? \\
Required evidence & A robustness metric or check across scenarios (e.g., worst-case, minimax regret, satisfactory thresholds) & Explicit recovery mechanism and performance trajectory, or a resilience metric (e.g., loss area, recovery time) & No failure in any scenario and a significant gain under a disruption; other feasible designs evaluated under the same scenario to confirm that the event is a disruption \\
Claim unsupported if & Performance reported only for the baseline scenario, or robustness claimed beyond the considered scenarios & Only aggregated scenario performance reported (no temporal pathway) & The design fails in some scenario (a gamble); the gain is not significant (robustness/resilience); the design only outperforms another design (relative performance); or all feasible designs gain similarly (not a disruption) \\
Energy-system example & Supply security and cost met in all disruption scenarios & Critical demand restored via islanding, storage dispatch, reconfiguration & A CHP unit with thermal storage that meets demand in all scenarios and lowers its net cost significantly below its baseline-scenario level in a price spike\\
\bottomrule
\end{tabularx}
\end{table*}

\begin{figure}[!h]
\centering
\begin{tikzpicture}[
  node distance=5mm and 7mm,
  q/.style={rectangle, draw, thick, fill=blue!6, text width=4.2cm, align=center, font=\footnotesize, inner sep=4pt},
  a/.style={rectangle, rounded corners, draw, dashed, text width=3.2cm, minimum height=2.2cm, align=center, font=\footnotesize},
  s/.style={rectangle, rounded corners, draw, fill=gray!12, text width=3.2cm, align=center, font=\footnotesize},
  arr/.style={-{Stealth}, thick},
  lab/.style={font=\scriptsize}]
\node[s, text width=4.2cm] (start) {Moderate/deep uncertainty (Figure~\ref{fig:Big picture})};
\node[q, below=of start] (q1) {\textbf{Q1}. How much performance violation can be tolerated across scenarios?};
\node[a, below=8mm of q1] (aflex) {\textbf{Small share of scenarios}\\[2pt] Flexible (DMDU) robust core: chance constraints, DRO, satisficing or regret-based (one-stage)};
\node[a, left=4mm of aflex] (awc) {\textbf{None, even in the worst case}\\[2pt] Worst-case robust core: static RO; no violation in any scenario (one-stage)};
\node[a, right=4mm of aflex] (ares) {\textbf{Temporary, if recovery can be organized}\\[2pt] Resilient core: ARO, design + recourse (two-/multi-stage)};
\node[q, below=12mm of aflex] (q2) {\textbf{Q2}. Are there investments or options whose value is activated by disruptions, without causing failure in any scenario, within risk tolerance and budget?};
\coordinate[above=5mm of q2.north] (m);
\node[s, right=of q2] (s2) {Keep the robust or resilient core; do \textbf{not} claim antifragility};
\node[s, below=of q2, fill=green!10, text width=4.2cm] (end) {Core + antifragile options};
\draw[arr] (start) -- (q1);
\draw[arr, dashed] (q1.west) -| (awc.north);
\draw[arr, dashed] (q1) -- (aflex);
\draw[arr, dashed] (q1.east) -| (ares.north);
\draw[thick] (awc.south) |- (m);
\draw[thick] (ares.south) |- (m);
\draw[thick] (aflex.south) -- (m);
\draw[arr] (m) -- (q2);
\draw[arr] (q2) -- node[lab, above]{no} (s2);
\draw[arr] (q2) -- node[lab, right]{yes} (end);
\end{tikzpicture}
\caption{Selection of coping strategies under moderate and deep uncertainty. Q1 shapes the core design by the tolerable violation: worst-case robustness allows no violation in any scenario, flexible (DMDU) robustness accepts violations in a small share of scenarios, and resilience accepts temporary degradation followed by recovery. 
Q2 determines whether antifragile options are added. Dashed boxes indicate core designs, after which the selection continues; solid boxes are endpoints.}
\label{fig:strategy_selection}
\end{figure}
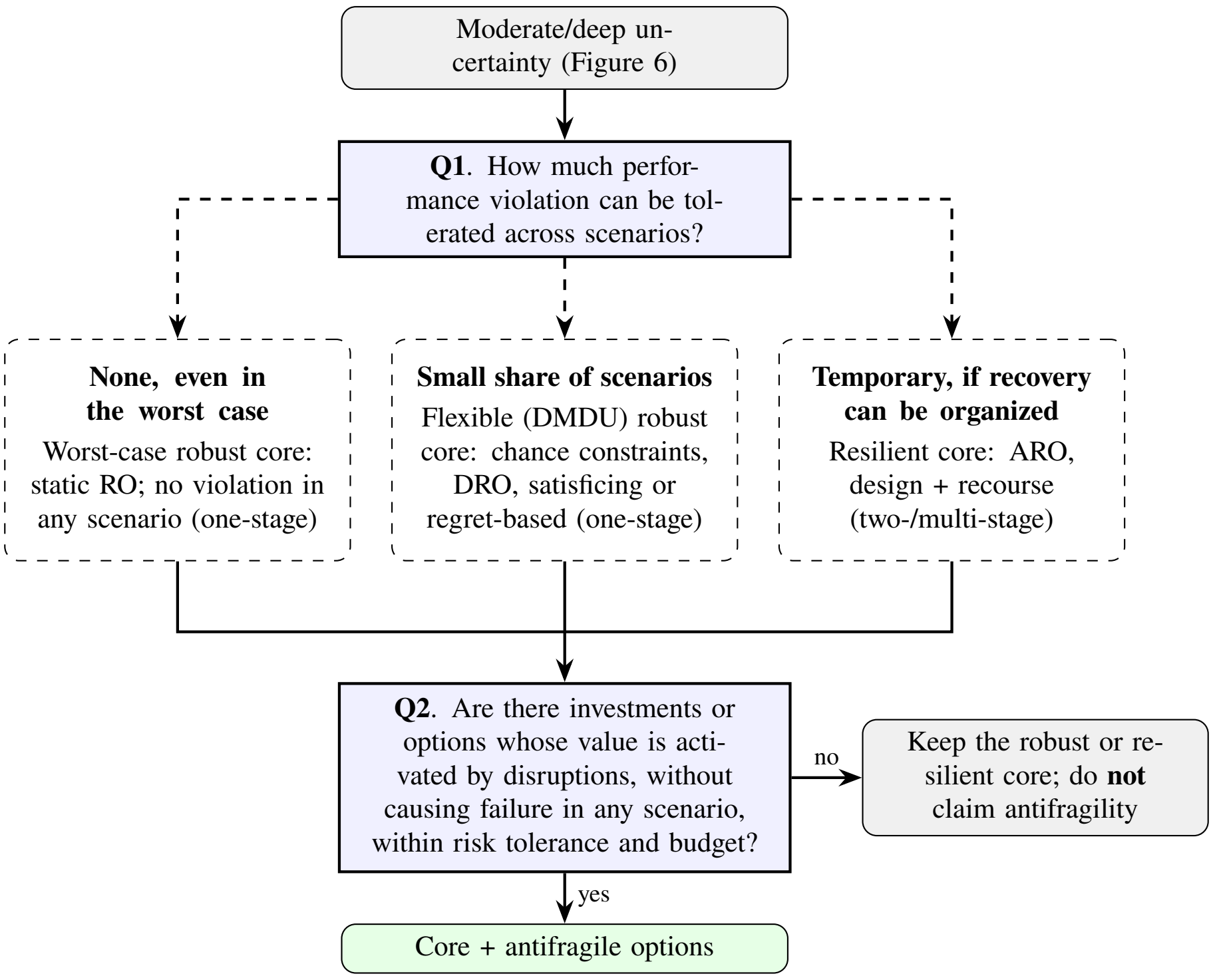

Figure~\ref{fig:strategy_selection} turns the continuum into two selection questions that extend the guideline of Figure~\ref{fig:Big picture}. Q1 shapes the core design by how much violation can be tolerated: none, even in the worst case (worst-case robustness, e.g., for safety-critical elements); violation in a small share of scenarios (flexible robustness); or temporary degradation followed by recovery (resilience/dynamic robustness). Q2 decides whether antifragile options are added to this core.
At this point, the continuum (Figure~\ref{fig:Paradigm_shift1}) has a direct computational reading. Moving from left to right along the adaptability axis increases the minimum decision staging required: from one-stage formulations (static robust, DRO, chance-constrained) through two-stage formulations (ARO, design-plus-recourse resilience) to multi-stage and policy-based formulations (restoration, self-healing, learning-based and adaptive policy optimization). 

\section{Conclusions}\label{Conclusions and limitations} 
In this study, we reviewed 102 studies to examine the state of the art in approaches for managing disruptions across the broad landscape of energy systems, classifying each study by disruption source, uncertainty level, coping strategy, solution method, decision staging, and whether the coping strategy it claims is actually implemented in its model formulation.
We identify two broad types of disruptions (exogenous and endogenous), each with several subcategories. These disruptions interact and affect each other, increasing system uncertainty, especially when stakeholders do not know or agree on the model structure, plausible future scenarios, or possible outcomes. Drawing on our review, we categorize three coping strategies, namely robustness, resilience, and antifragility, used to address higher uncertainty in energy systems.

This review has three main contributions. (1) We construct a mapping between disruption sources and uncertainty levels.
(2) We provide a systematic survey of claimed versus implemented coping strategies. Rather than recording the terminology each study uses, we assessed whether the strategy is presented in the objective function, constraints, or decision mechanism. This inspection reveals a terminological gap. Among the reviewed studies, resilience is the most frequently over-claimed strategy. Some studies claim resilience and quantify it only ex post through indices, simulations, or assessment factors, or use the term without specifying an analytical method. Antifragility shows the widest gap: among all the reviewed studies claiming antifragile outcomes, only one verifies the defining criterion that performance gain under increasing variability exceeds performance loss.
(3) Building on (1) and (2), we derive a flowchart linking disruption sources and uncertainty levels to coping strategies, solution approaches, and appropriate methodologies. This guideline recommends a shift away from probabilistic methods and single-scenario optimization toward preparedness across multiple plausible futures. Overall, none of the reviewed coping strategies is universally superior: they operate differently, suit different contexts and aims, and their suitability depends on the decision problem characteristics and the decision-maker preferences rather than on the disruption source or uncertainty level alone.

Several limitations of the review design warrant note. First, the search relies on a specific set of keywords, while the literature describes uncertainty and disruptions using diverse terminology. In particular, the query does not include ``robust*'' or related terms such as recovery, restoration, adaptation, flexibility, reliability, and vulnerability. As argued in Section~\ref{methodology}, the omission of ``robust*'' leads, if anything, to an underestimation of robustness-oriented studies, since such studies are identified only when they also refer to disruptions or resilience; the omission of the remaining terms may exclude studies that address resilience-type questions without using resilience or disruption terminology. Expanding the keyword set would capture more related work, but at the cost of a substantially broader screening effort.
Second, we focused on studies addressing energy systems broadly, including power networks, multi-energy resources, and energy supply chains, and excluded publications focused only on specific technological applications (e.g., batteries or electric vehicles), which do not generalize to system-level disruptions.

Two research directions follow. First, antifragility requires well-defined measurement approaches to evaluate its effectiveness under deep uncertainty; the convexity response test remains the only formal criterion applied in the reviewed literature and is a prerequisite for treating antifragility as an operational design objective rather than a descriptive label. Second, DMDU methods rarely integrate into optimization-based energy-system studies, despite their suitability for multi-criteria evaluation of options across many plausible futures. Integrating DMDU with 
multiobjective decision-making would allow adaptation and learning to be assessed alongside resistance, which current robustness-focused multiobjective studies rarely address.

\section*{Author contribution}
Ghazaleh Saboori: Conceptualization, Data curation, Investigation, Methodology, Formal analysis, Visualization, Writing – original draft, Review \& editing.
Giovanni Misitano: Supervision, Review \& editing, Validation.
Soumen Atta: Review \& editing, Validation, Supervision.
Erin Baker: Methodology, Review \& editing.
Babooshka Shavazipour: Conceptualization, Funding acquisition, Methodology, Validation, Writing – original draft, Review \& editing, Supervision.

\section*{Acknowledgments}
This project is partly funded by the Research Council of Finland under grant numbers 360133 (Gh.Saboori and B.Shavazipour)
 and 355346 (G.Misitano). This research relates to the thematic research area Decision Analytics utilizing Causal Models and Multi-objective Optimization (\href{https://www.jyu.fi/en/projects/decision-analytics-utilizing-causal-models-and-multiobjective-optimization-demo}{DEMO}) at the University of Jyvaskyla. All authors gratefully acknowledge Juho Roponen, Bhupinder Saini, and Juuso Pajasmaa for their valuable feedback, which helped improve this paper.

\section*{Declaration of competing interest}
The authors declare that they have no known competing financial interests or personal relationships that could have influenced the work reported in this paper.

\printbibliography
\appendix
\section{Appendix}
\label{Appendix}


{\small
\begin{longtable}{p{5cm} p{1.8cm} p{7cm}}
\caption{Claimed versus implemented robustness. Implementation levels:
in formulation (an uncertainty set, worst-case, adaptive, information-gap,
scenario-satisficing, or formal-imprecision mechanism enters the model and
drives the solution, under either the worst-case or flexible robustness
definition); partial (multi-scenario approximation that does not
achieve full multi-scenario robustness); in decision analysis (robustness
evaluated through stress-testing, scenario discovery, simulation, or
post-processing over sampled futures rather than within the optimization
model); label only (robustness claimed without a corresponding mechanism).}
\label{tab:claim_reality_robustness} \\
\hline
\textbf{Study} & \textbf{Implementation} & \textbf{Mechanism reported in the review} \\
\hline
\endfirsthead
\hline
\textbf{Study} & \textbf{Implementation} & \textbf{Mechanism reported in the review} \\
\hline
\endhead
\multicolumn{3}{l}{\textbf{Worst-case robust optimization}} \\\hline
\citet{chen2026robust} & In formulation & Worst-case robust IES configuration \\
\citet{drouet_selection_2015} & In formulation & Maximize the worst outcome across all scenarios and models \\
\citet{faisal2026robust} & In formulation & Budgeted min--max robust optimization \\
\citet{ghahramani_addressing_2024} & In formulation & Min--max objective for the risk-averse case; bounded uncertainty sets for renewable generation and demand \\
\citet{hassankashi2026flexible} & In formulation & Voltage-stability-aware flexible renewable scheduling \\
\citet{liang_two-stage_2024} & In formulation & Resilience-oriented robust operation for PV-battery buildings through enforced self-sufficiency, but not a formal min--max RO model \\
\citet{pradana2026unified} & In formulation & A combined objective containing expected scenario performance and a worst-case robust term \\
\citet{sui_self-sustaining_2023} & In formulation & Max-min planning for post-disaster island energy systems \\
\citet{zhang_hybrid_2023} & In formulation & Min--max robust optimization \\
\multicolumn{3}{l}{\textbf{Distributionally robust optimization (DRO)}} \\\hline
\citet{chen2026kullback} & In formulation & Kullback--Leibler-divergence DRO for low-carbon buildings \\
\citet{li_hybrid_2025} & In formulation & DRO for hybrid storage scheduling \\
\citet{li_cyber-resilient_2025} & In formulation & CVaR-based DRO for cyber-resilient scheduling, copula-based spatial--temporal ambiguity set \\
\citet{lotfi_data-driven_2024} & In formulation & Stochastic maximin objectives and data-driven DRO \\
\citet{lu_combined_2023} & In formulation & Chance-constrained DRO in electrical and heat load restoration \\
\citet{omrani_dynamic_2024} & In formulation & Chance-constrained DRO in predictive congestion management \\
\citet{wang2026behaviorally} & In formulation & Wasserstein ambiguity set, worst-case expectation, risk weight, and operational-loss constraint \\
\citet{wu2025hybrid} & In formulation & DRO for cascading-failure recovery in coupled networks \\
\citet{xie2026data} & In formulation & Data-driven DRO with generative scenario models \\
\citet{xu2026two} & In formulation & Wasserstein ambiguity sets for hybrid industrial processes \\
\citet{yan2026enhanced} & In formulation & Data-driven DRO for electricity-gas-heat systems \\
\citet{yang_shared_2025} & In formulation & Wasserstein-metric DRO for shared storage; multi-scenario approximation \\
\citet{yaseen2026resilient} & In formulation & Bilevel DRO framework \\
\citet{zhao_enhancing_2025} & In formulation & Wasserstein DRO; min worst-case expected rescue, energy and wildfire-risk costs \\
\citet{zhao_enhancing_2025-1} & In formulation & Wasserstein DRO in dispatch formulation \\
\citet{zhu_robust_2020} & In formulation & Hybrid box-polyhedral DRO for multi-vector energy hubs \\
\multicolumn{3}{l}{\textbf{Adjustable robust optimization (ARO)}} \\\hline
\citet{aghamohamadi_block-coordinate-descent_2022} & In formulation & Tri-level min--max--min ARO with uncertainty budgets \\
\citet{cheng_adaptive_2018} & In formulation & Minimax robust multiobjective optimization with limited adaptive adjustment \\
\citet{gu_robust_2024} & In formulation & Max--min--max planning and operational ARO formulation for electricity-hydrogen islands \\
\citet{habib_robust_2025} & In formulation & Robust mixed-integer second-order conic day-ahead scheduling \\
\citet{han_cooperative_2025} & In formulation & Adjustable RO; min--max--min objective and uncertainty constraints \\
\citet{jia2026coordinated} & In formulation & Multi-stage ARO with CVaR tail-risk control \\
\citet{jin_robust_2025} & In formulation & Adaptive RO for flexible-renewable systems \\
\citet{jing2026resilience} & In formulation & Budgeted repair-time uncertainty and min--max--min recourse \\
\citet{lan_robust_2025} & In formulation & Adjustable conservatism via maximum allowable deviations \\
\citet{ma_coordinated_2025} & In formulation & Two-stage robust configuration in port multi-energy systems; box uncertainty and min--max--min recourse \\
\citet{seyednouri2026distributed} & In formulation & Distributed ARO via ADMM under renewable/demand uncertainty \\
\citet{wen2025data} & In formulation & Tri-layer min--max--min ARO \\
\multicolumn{3}{l}{\textbf{Information Gap Decision Theory (IGDT)}} \\\hline
\citet{hadi2026robust} & In formulation & Worst-case budgeted RO in sizing and IGDT in operation \\
\citet{sun2025two} & In formulation & IGDT for renewables + fuzzy chance constraints for load \\
\citet{zheng2026information} & In formulation & IGDT: aspiration-level constraint and maximization of the unified uncertainty horizon \\
\multicolumn{3}{l}{\textbf{Multi-scenario approximations}} \\\hline
\citet{lotfi_antifragile_2023} & In formulation & Maximum-scenario and EVaR terms \\
\citet{lotfi_antifragile_2023-1} & In formulation & Maximum-scenario cost and CVaR \\
\citet{oskouei_multi-stage_2023} & In formulation & Hybrid robust--stochastic optimization \\
\citet{olleik2026planning} & Partial & Receding-horizon planning updating decisions as scenario information evolves \\
\citet{wang_analysis_2024} & In formulation & Multi-timescale (day-ahead/intra-day) scheduling under stochastic source--load--CCS uncertainty \\
\citet{zhao2025two} & In formulation & Weighted normal and heat-wave scenarios \\
\multicolumn{3}{l}{\textbf{Flexible robustness: DMDU and scenario-satisficing}} \\\hline
\citet{baker_finding_2017} & In formulation & Robust Portfolio Decision Analysis identifies non-dominated portfolios and core/exterior individual investments \\
\citet{baker_robust_2025} & In decision analysis & Formal post-processing implementation through belief and Pareto dominance \\
\citet{dangelo2026design} & In formulation & Design testing against representative historical weather scenarios without probabilistic weights \\
\citet{hashemizadeh2026optimal} & In formulation & Inverse multi-objective RO with Taguchi robust design and NSGA-II \\
\citet{kalra_agreeing_2014} & In decision analysis & DMDU framework: robustness evaluated across many futures in the decision analysis \\
\citet{lempert_managing_2007} & In decision analysis & Simulation-based decision criterion and post-processing/search over strategy--future outcomes \\
\citet{laveneziana2026potential} & In formulation & Scenario-based transition planning across biomethane pathways \\
\citet{tangi2026global} & In decision analysis & DMDU stress-testing and scenario discovery across thousands of sampled futures \\
\multicolumn{3}{l}{\textbf{Formal imprecision formalisms (boundary of the two traditions)}} \\\hline
\citet{hosseinzadeh2026mixed} & In formulation & Possibilistic programming with necessity/possibility measures \\
\citet{liu2025distribution} & In formulation & Fuzzy membership functions with grey system theory \\
\multicolumn{3}{l}{\textbf{Reliability simulation}} \\\hline
\citet{zhou_integrated_2020} & In decision analysis & Discrete-time Markov pump-failure model with Monte Carlo simulation and pipeline scheduling optimization for maximum supply capacity \\
\multicolumn{3}{l}{\textbf{No robustness mechanism}} \\\hline
\citet{sharmina_envisioning_2019} & Label only & Literature review and expert-based methodological assessment; no model \\
\citet{singh_machine_2024} & Label only & SVR-based renewable forecasting and adaptive energy management; no robustness mechanism \\
\hline
\end{longtable}
}

{\small
\begin{longtable}{p{5cm} p{1.8cm} p{7cm}}
\caption{Claimed versus implemented resilience. Implementation levels:
in formulation (a post-disruption recovery pathway, i.e.\ time-indexed
performance restored through recourse decisions such as repair,
reconfiguration, or restorative dispatch, is modeled); implemented as
robustness (resilience claimed, but performance is protected in advance
through buffers, redundancy, load-not-served minimization, or robust or
distributionally robust protection, without a modeled recovery pathway);
measured only (resilience quantified ex post through indices, simulation,
or assessment factors); label only (term used without a specified
analytical method).}
\label{tab:claim_reality_resilience} \\
\hline
\textbf{Study} & \textbf{Implementation} & \textbf{Mechanism reported in the review} \\
\hline
\endfirsthead
\hline
\textbf{Study} & \textbf{Implementation} & \textbf{Mechanism reported in the review} \\
\hline
\endhead
\multicolumn{3}{l}{\textbf{Recovery pathway modeled}} \\\hline
\citet{jing2026resilience} & In formulation & Unserved-load cost, interruption duration and time to restore components and the complete system \\
\citet{lv_two-stage_2024} & In formulation & Load-loss and three resilience objectives; probability-weighted disaster/interruption scenarios for planning, followed by scenario-specific operational redispatch \\
\citet{oskouei_multi-stage_2023} & In formulation & Stage-specific objectives, hard constraints, load-survival decisions and recovery actions \\
\citet{ren_optimal_2023} & In formulation & Resilience evaluation factors and marginal cost analysis for critical loads; the system recharges the battery and restores the normal economic operating mode after the disaster ends \\
\citet{sui_self-sustaining_2023} & In formulation & Post-disaster island energy systems; line repair followed by network reconfiguration and island merging, which progressively restores power supply to previously disconnected loads \\
\citet{wu2025hybrid} & In formulation & Recovery decisions, service constraints and recovery-time metrics \\
\citet{yaseen2026resilient} & In formulation & DRO and CVaR-constrained control; islanding success, voltage stability, recovery time \\
\multicolumn{3}{l}{\textbf{No recovery pathway modeled}} \\\hline
\citet{appiah2026optimizing} & Implemented as robustness & 3R (reliability--resilience--renewability) metric in energy-mix selection \\
\citet{cicek_resilience-oriented_2025} & Implemented as robustness & Outage and uninterrupted-supply constraints, evaluated in outage cases; no resilience objective, index, or recovery model \\
\citet{fonseca2026resilience} & Implemented as robustness & Hours of Autonomy of Critical Power (HACP) and VoLL as design targets for PV-battery sizing \\
\citet{hajialigol2026hierarchical} & Implemented as robustness & Hierarchical RL-MPC (LSTM-based HVAC control + district-level RL) with comfort penalties and constraints \\
\citet{javidsharifi2026resilience} & Implemented as robustness & Load-not-served penalization, coordinated power sharing and disruption-scenario assessment \\
\citet{li_cyber-resilient_2025} & Implemented as robustness & Two-stage defensive preparation + real-time corrective response to FDI attacks \\
\citet{li_hybrid_2025} & Implemented as robustness & Storage management with emergency backup during low-generation periods \\
\citet{li2026mitigating} & Implemented as robustness & Scenario stress-testing with elasticity-interval risk assessment \\
\citet{liang_two-stage_2024} & Implemented as robustness & Self-sufficiency requirements, state-of-charge shortfall constraint and probability-weighted resilience penalty \\
\citet{lotfi_antifragile_2023, lotfi_antifragile_2023-1} & Implemented as robustness & Adjustable capacities, facility redundancy and scenario-based network design \\
\citet{lotfi_data-driven_2024} & Implemented as robustness & Data-driven robust optimization with resilience constraints; no modeled recovery \\
\citet{ren_integrated_2022} & Implemented as robustness & Load-shedding reductions, backup thermal storage and reliability simulations \\
\citet{singh2025resilient} & Implemented as robustness & Multi-agent RL in environment dynamics, coalition decisions and reward formulation, evaluated under crisis/failure scenarios \\
\citet{soren_resiliency_2021} & Implemented as robustness & Disruption-aware facility design, multi-feedstock redundancy, scenario-dependent procurement and unmet-demand penalties \\
\citet{soren_resilient_2019} & Implemented as robustness & Disruption-aware facility design, scenario-dependent procurement and unmet-demand penalties \\
\citet{tangi2026global} & Implemented as robustness & DMDU mapping of sampled futures to identify viable configurations \\
\citet{wang2026behaviorally} & Implemented as robustness & Wildfire-affected constraints and risk limits; safety validation and stress tests \\
\citet{zhang_exploring_2025} & Implemented as robustness & Stress-test alternative generation \\
\citet{zhao_enhancing_2025} & Implemented as robustness & Wildfire resilience as objective function; critical-service continuity and adaptive disaster response \\
\citet{zhao_enhancing_2025-1} & Implemented as robustness & Explicit reserve and critical-load maximization with unmet-demand penalties \\
\citet{zhao2025two} & Implemented as robustness & Heat-wave scenarios in two-stage stochastic capacity planning \\
\multicolumn{3}{l}{\textbf{Measured only}} \\\hline
\citet{galinis_implications_2020} & Measured only & Post-processing model, not a recovery formulation \\
\citet{ghasemi_resilient_2025} & Measured only & Priority-weighted load-shedding cost, post-damage reconfiguration and load-shedding minimization \\
\citet{kharazishvili2025enhancing} & Measured only & Integrated index of threat probability, vulnerability, adaptive response \\
\citet{khosravi2026networked} & Measured only & ML output and performance-evaluation layer \\
\citet{kumar_optimizing_2025} & Measured only & Probabilistic capacity margins expressing resilience \\
\citet{li2026climate} & Measured only & Composite multi-dimensional index across 178 cities \\
\citet{macmillan_microgrid_2024} & Measured only & Post-optimization outage simulation using probability of survival, expected survival time, and Area Under the Curve (AUC) \\
\citet{rachunok_sensitivity_2020} & Measured only & Recovery patterns and system responses under different disaster impacts \\
\citet{shishodia_supplier_2022} & Measured only & Measurable vulnerability-reduction and response factors for supplier assessment \\
\citet{sun2025seismic} & Measured only & Pre-event hardening and scenario-dependent post-event power--gas--heat dispatch \\
\citet{teng2026distributed} & Measured only & An algorithmic disturbance-tolerance and stability property \\
\citet{yang2026methodology} & Measured only & Sequential Monte Carlo quantification of linepack contribution, without active optimization \\
\multicolumn{3}{l}{\textbf{Label only}} \\\hline
\citet{ghahramani_optimal_2024} & Label only & Demand response, storage, multi-energy coordination and unmet-load minimization \\
\citet{habib_robust_2025} & Label only & Load-shedding minimization, voltage security and flexible resources \\
\citet{han_cooperative_2025} & Label only & Cooperative flexibility, storage and adaptive robust dispatch \\
\citet{leprince_can_2023} & Label only & Mainly inferred or labeled from design performance across ordinary uncertainty scenarios \\
\citet{liu_multi-agent_2025} & Label only & Operational flexibility and energy-buffering mechanisms \\
\citet{panahi_data-driven_2024} & Label only & Disruption-aware network design and redundancy strategies \\
\hline
\end{longtable}
}

\end{document}